\documentclass[11pt, twoside, a4paper, reqno]{amsart}

\usepackage{amsfonts, amssymb, amscd, amsmath, amsthm}
\usepackage[utf8]{inputenc}
\usepackage{graphicx}
\usepackage{float}
\usepackage{multicol}
\allowdisplaybreaks 
\usepackage{mathtools}
\usepackage{amsmath, amssymb}
\usepackage{amscd}
\usepackage{xcolor}
\usepackage{tikz-cd} 
\usepackage{graphicx} 
\usepackage{enumitem}
\usepackage{caption}
\DeclareCaptionLabelFormat{myformat}{F#2}
\allowdisplaybreaks 
\usepackage{mathtools}
\usepackage[bookmarksnumbered, colorlinks, plainpages]{hyperref}

\usepackage{comment}
\usepackage[margin=0.9in,footskip=0.2in]{geometry}
\usepackage{xcolor}
\usepackage[font=small,labelfont=bf]{caption}

\newtheorem{theorem}{Theorem}[section]
\newtheorem{lemma}[theorem]{Lemma}
\newtheorem{corollary}[theorem]{Corollary}
\newtheorem{example}[theorem]{Example}
\newtheorem{remark}[theorem]{Remark}
\newtheorem{note}[theorem]{Note}
\newtheorem{proposition}[theorem]{Proposition}
\theoremstyle{definition}
\newtheorem{definition}[theorem]{Definition}

\title[Numerical range of semilinear quaternionic operators]{Numerical range of semilinear quaternionic operators}
\author[S.K. Pamula]{Santhosh Kumar Pamula}
\address{Department of Mathematical Sciences, Indian Institute of Science Education and Research (IISER) Mohali, Knowledge City, S.A.S Nagar, Punjab 140306, Punjab, India}
\email{santhoshkp@iisermohali.ac.in}

\author[K. K. Patel]{Kuldeep K. Patel}
\address{Department of Mathematical Sciences, Indian Institute of Science Education and Research (IISER) Mohali, Knowledge City, S.A.S Nagar, Punjab 140306, Punjab, India}
\email{mp22011@iisermohali.ac.in}


\date{\today}

\begin{document}
\maketitle
\begin{abstract}
Semilinear operators on a right quaternionic Hilbert space $\mathcal{H}$ is defined through automorphisms of the division ring of quaternions $\mathbb{H}.$ The automorphisms of $\mathbb{H}$ are precisely conjugation by non-zero quaternions. We call a semilinear operator defined through conjugation by a unit imaginary quaternion $m$ as ``$m$-semilinear" and define the notion of $m$-conjugation operators on $\mathcal{H}$. 

In this article, our aim is to study the convexity of the numerical range of $m$-semilinear operators and their geometric structure. We prove that the numerical range of $m$-semilinear operator is not necessarily convex, but it is star-shaped. However, it is symmetric about the $m$-axis $\{m \beta:\; \beta \in \mathbb{R}\}$ and its intersection with the right half of the $\mathbb{C}_{m}$-plane is convex, where $\mathbb{C}_{m}=\left\{\alpha+ m\beta:\; \alpha, \beta \in \mathbb{R}\right\}$. We then obtain necessary and sufficient conditions for the convexity of numerical range of $m$-semilinear operators and describe their geometric properties through examples. In particular, we prove that the numerical range of any $m$-conjugation is a $3$-dimensional unit sphere when $\mathcal{H}$ is one dimensional and it is a $3$-dimensional closed unit ball when the dimension of $\mathcal{H}$ is at least $2.$
\end{abstract}


\section{Introduction}
In view of their vital role in quantum mechanics, quaternions and the linear operators on right quaternionic Hilbert spaces have been well studied by mathematicians and physicists. The literature is vast; however, to name a few, see \cite{Yeung 1984, Yeung, Yeung 1995, CDM, Coxeter, GMP, M, Santhosh, ST, STZ, Zhang 1995, Zhang 1997}. In particular, we refer the reader to the work of F. Zhang \cite{Zhang 1997} for an expository on quaternion matrices. Using the equivalence relation of quaternions the right eigenvalues of a quaternionic matrix can be realized as $3$-dimensional spheres around real line. Generalizing this concept, the notion of $S$-spectrum has been defined in \cite{CSS}. Several versions of spectral theorem for quaternionic normal operators based on the S-spectrum can be found in \cite{ACK,CGK,GMP,RK}. On the other hand, the notion of numerical range has been extended to quaternionic linear operators. The numerical range of a bounded (right) quaternionic linear operator $T$ on a right quaternionic Hilbert space $\mathcal{H},$ is given by 
\begin{equation*}
W_{\mathbb{H}}(T) := \left\{\langle x ,T(x) \rangle : \; x \in \mathcal{H}, \|x\|=1 \right\}.    
\end{equation*}
 The numerical range $W_{\mathbb{H}}(T)$ is not necessarily convex (see \cite{ST, STZ, Zhang 1997}) but it is connected on the real line and star-shaped \cite{Yeung 1984, CDM}. In fact, the upper bild of the complex setion $W_{\mathbb{H}}^{+}(T)=W_{\mathbb{H}}(T) \cap \mathbb{C}^{+}$ is convex (see \cite{ Yeung 1984, Yeung, Yeung 1995, Santhosh, STZ}). 

Along with linear operators on complex Hilbert space $H$, the study of complex antilinear operators plays a significant role in various applications (for example, see \cite{Camara, Camara 2020,  GPP, GP, HR, KLL 2021, KLL 2023, PSW}). In the case of complex Banach space $X$, the concepts of isotropic vectors and complex symmetric operators has been introduced via their dual spaces in  \cite{CHL}, whereas the numerical range of complex antilinear operators on $X$ is first studied in \cite{CHL 2021}. The work of Ko\l aczek and M\"uller \cite{KM} gives a great insight for results related to the complex antilinear operators on $X$ and joint numerical range on the complex Hilbert space $H$. At first, Hur and Lee \cite{HL} proved that the numerical range of any complex antilinear operator is a circle when $H$ is $1$-dimensional and it is an annulus region when the dimension of $H$ is at least $2$ \cite[Theorem 2.5]{HL}. In particular, the numerical range need not to have zero. In $2024$, the authors of \cite{KM} showed that the numerical range of complex antilinear operator always has zero in it when the dimension of $H$ is at least $2$ (see \cite[Proposition 2.1]{KM}). This ensures that the numerical range of complex antilinear operators is convex when $H$ is at least $2$-dimensional. 

We understand that the notion of bounded complex antilinear operator is a particular case of continuous semilinear maps (see \cite{Porteous}). Since there are only two automorphisms of $\mathbb{C},$ it turns out that a semilinear map between two complex Hilbert spaces is either a linear or an antilinear (conjugate linear) operator. The concept of semilinear maps on a right quaternionic Hilbert space $\mathcal{H}$ is available in the literature (see \cite{DLM, Porteous, Taylor}). But in the case of quaternions, there are infinitely many automorphisms and anti automorphisms and therefore, the semilinear maps. We restrict our attention to a particular class of semilinear maps defined on a right quaternionic Hilbert space $\mathcal{H}$ and call it  $m$-semilinear operators and also define the class of $m$-conjugations where $m$ is a unit imaginary quaternion (see Definition \ref{Defn: semilinear} and Definition \ref{m-conjugation}).
This will enable us to realize a real linear operator on $\mathcal{H}$ as a sum of quaternionic (right) linear, $m$-semilinear, $n$-semilinear and  $mn$-semilinear operators for some unit imaginary quaternions $m$ and $n$ satisfying $mn=-nm$ (see Remark \ref{Rmk: decomposition}). If $J_{m}$ denotes $m$-conjugation on $\mathcal{H},$ then we show that there exists a Hilbert basis $\mathcal{N}$ with respect to which $J_{m}$ can be seen as a reflection onto $\mathcal{H}$ (see Lemma \ref{Hilbert basis} and Theorem \ref{conjugation}). Next, we study the convexity and geometric structure of numerical range of $m$-semilinear operator $A_{m}$, which is denoted by $W_{\mathbb{H}}(A_{m}).$ Unlike the case of complex antilinear operators $W_{\mathbb{H}}(A_{m})$ is not necessarily convex when dim$(\mathcal{H}) \geq 2$ (see Example \ref{non convexity}). The main results of Section $4$ are summarized below.
\begin{itemize}
    \item $W_{\mathbb{H}}(A_{m})$ is star-shaped (see Lemma \ref{numerical range of A_{m}}).
    \item $W_{\mathbb{H}}(A_{m}) \cap \{\alpha m : \; \alpha \in \mathbb{R}\}$ is a nonempty connected subset of star-center of $W_{\mathbb{H}}(A_{m})$ (see Proposition \ref{intersection with real line}).
    \item  $W_{\mathbb{H}}(A_{m}) \cap H_{m}^{+}$ is convex, where $H_{m}^{+} = \{\alpha + m \beta  : \alpha \geq 0 , \; \beta \in \mathbb{R}\}$ (see Theorem \ref{intersection of A_{m} with right half C_{m} plane}).
    \item Let $n$ be a unit imaginary quaternion satisfying $mn=-nm$. Then $W_{\mathbb{H}}(A_{m})$ may not intersect $\mathbb{C}_{n}$ (see Remark \ref{need not to intersect opposite planes}). Incase, $W_{\mathbb{H}}(A_{m}) \cap \mathbb{C}_{n} \neq \emptyset$ then this intersection contains circular regions (see Theorem \ref{inclusion of circles in opposite plane}).  
    \item Necessary and sufficient conditions for the convexity of $W_{\mathbb{H}}(A_{m})$ (see Theorem \ref{convexity conditions}).
\end{itemize}
Finally, we show that the numerical range of any $m$-conjugation is a $3$-dimensional unit sphere when dim$(\mathcal{H}) = 1$ and a $3$-dimensional closed unit ball when dim$(\mathcal{H}) \geq 2$ (see Theorem \ref{numerical range of m-conjugation}).

\section{Preliminaries}
The set $\mathbb{H} = \{q_{0}+q_{1}i+q_{2}j+q_{3}k : \; q_{0},q_{1},q_{2},q_{3} \in \mathbb{R}\}$ forms a noncommutative division ring with respect to the pointwise addition and multiplication given by the following rules.
\begin{enumerate}
    \item [$(1)$] $i^{2}=j^{2}=k^{2}=-1.$
    \item [$(2)$] $i\cdot j=-j\cdot i;\; \; j\cdot k = -k\cdot j;\; \; k\cdot i = -i\cdot k.$ 
    \item [$(3)$] $(au)(bv)=(ab)(uv),$ far any $a,b \in \mathbb{R}$ and $u,v \in \{1,i,j,k\}.$
    \item [$(4)$] $s\cdot (q+p)=(s\cdot q) + (s\cdot p),$ for any $s,p,q \in \mathbb{H}.$
\end{enumerate}
Then the elemnts of $\mathbb{H}$ are called as `quaternions' and the set $\mathbb{H}$ is called as `the set of quaternions'. For simplicity, we omit multiplication sign `$\cdot$' between two quaternions. For any  $q=q_{0}+q_{1}i+q_{2}j+q_{3}k \in \mathbb{H},$ we define the real part of $q, \; Re(q):=q_{0}$ and the imaginary part of $q, \; Im(q):= q_{1}i+q_{2}j+q_{3}k.$ The conjugate and the modulus of $q$ are defined respectively as 
$$\overline{q} = q_{0}-(q_{1}i+q_{2}j+q_{3}k), \;\;\;\; |q| = \sqrt{q_{0}^{2}+q_{1}^{2}+q_{2}^{2}+q_{3}^{2}}.$$
For $q \in \mathbb{H}\setminus\{0\}$, the inverse is given by $q^{-1}=\frac{\overline{q}}{|q|^{2}}.$ For any $p,q \in \mathbb{H},$ define a relation $(\sim)$ as
$$p \sim q \text{ if and only if } p=s^{-1}qs, \text{ for some } s \in \mathbb{H} \setminus \{0\}.$$ This is an equivalence relation on $\mathbb{H}$ and the equivalence class $[q]$ of $q \in \mathbb{H},$ is given by \cite[Theorem 2.2]{Zhang 1997}
\begin{equation*}
  [q]=\left\{p \in \mathbb{H}: \; Re(q)=Re(p), \; |Im(q)|=|Im(p)|\right\}.
\end{equation*}
The set of all imaginary unit quaternions, denoted by $\mathbb{S}$, is defined as
\begin{equation*}
    \mathbb{S}:= \{q \in \mathbb{H}: \; q^{2}=-1\}=\{q \in \mathbb{H} : \; \overline{q}=-q,|q|=1\}.
\end{equation*}
For each $m\in \mathbb{S},$ the set $\mathbb{C}_{m}:=\{\alpha +m \beta : \; \alpha ,\beta \in \mathbb{R}\}$ is a real subalgebra of $\mathbb{H}$ generated by $\{1,m\}$. We call this as $\mathbb{C}_{m}$-plane. The upper half and the right half of $\mathbb{C}_{m}$-plane  is defined respectively as  
$$ \mathbb{C}_{m}^{+}:=\left\{\alpha +m  \beta : \; \alpha \in \mathbb{R},\beta \geq 0\right\}, \; \; \; H_{m}^{+}:= \mathbb{C}_{m}^{+}\overline{m} = \left\{\alpha +m  \beta : \; \alpha \geq 0,\beta \in \mathbb{R}\right\}.$$ 
Note that $\mathbb{C}_{m} \cap \mathbb{C}_{v} = \mathbb{R}$ for $m \neq \pm v.$ For any $\theta \in \mathbb{R},\; m \in\mathbb{S}$ we define $e^{m\theta}=\cos(\theta)+m\sin(\theta) \in \mathbb{C}_{m}.$ Since, for every $q \in \mathbb{H}\setminus \mathbb{R}$ we see that 
\begin{equation} \label{Equation: decompofq}
    q = Re(q) + \frac{Im(q)}{|Im(q)|}\; |Im(q)|,
\end{equation}
where $\frac{Im(q)}{|Im(q)|} \in \mathbb{S}$ and so, $\mathbb{H} = \bigcup \limits_{m\in \mathbb{S}} \mathbb{C}_{m}.$ If $U \subset \mathbb{H},$ then we define the projection of $U$ onto the $\mathbb{C}_{m}$-plane as 
$$ (U:\mathbb{C}_{m}) := \Big\{\frac{1}{2}\left (q+\overline{q}\right ) - \frac{1}{2}\left (qm+\overline{qm}\right )m : \; q \in U \Big\} $$   
and the projection of $U$ onto $\mathbb{R}$ by   
$$ (U:\mathbb{R}) := \{Re(q) : \; q \in U\} = \Big\{\frac{1}{2}\left (q+\overline{q}\right ) : \; q \in U \Big\}.  $$ 
Similarly, if we consider the $m$-axis i.e., $Y:= \{\alpha m : \; \alpha \in \mathbb{R}\}$ then we define the projection of $U$ onto $Y$ by   
$$ (U:Y) := \Big\{-\frac{1}{2}\left (qm+\overline{qm}\right )m: \; q \in U \Big\}.$$ 
\begin{definition}\label{star-shaped}
Let $U$ be a subset of $\mathbb{H}$. Then $U$ is said to be
\begin{enumerate}
    \item[(i)] {\bf convex} if for every $p,q \in \mathbb{H},$ the set $\left\{ tq + (1-t)p : \; t \in [0,1] \right\} \subseteq U. $\\
    
    \item[(ii)] {\bf star-shaped} if there exists a quaternion $p \in U$ such that
$$ \left\{tq + (1-t)p : \; t \in [0,1] \right\} \subseteq U, \; \text{ for all } q \in U.$$
Further, if $U \subseteq \mathbb{H}$ is star-shaped, then its `star-center' is defined as  
$$\mathcal{C}(U): = \Big\{ p \in U : \; \left\{tq + (1-t)p : \; t \in [0,1] \right\} \subseteq U , \text{ for all } q \in U \Big\}.$$
\end{enumerate} 
\end{definition}
\begin{definition}
Let $\mathcal{H}$ be a right $\mathbb{H}$-module. The inner porduct $\langle \cdot , \cdot \rangle$ is a map from $\mathcal{H} \times \mathcal{H} \to \mathbb{H}$ satisfying, 
\begin{enumerate}
    \item [$(1)$] $\langle x, x\rangle \geq 0$ for all $x \in \mathcal{H}.$ Further, $\langle x , x \rangle = 0 $ if and only if $x = 0$.
    \item [$(2)$] $\langle x,\;  y+ z\cdot q \rangle = \langle x,\;  y \rangle+\langle x,\;   z  \rangle q $ for every $x,y,z \in \mathcal{H},\; q \in \mathbb{H}.$
    \item [$(3)$] $\langle x,\; y\rangle = \overline{\langle y,\; x \rangle}$ for every $x,y \in \mathcal{H}.$
\end{enumerate}
 Here we consider that the inner product $\langle \cdot, \cdot\rangle$ is linear in the second variable and conjugate linear in the first variable. If $\mathcal{H}$ is complete with respect to the norm given by $\|x\|: = \langle x, x\rangle^{\frac{1}{2}},$ for all $x \in \mathcal{H},$ then $\mathcal{H}$ is called  right quaternionic Hilbert space.
\end{definition}
For example, the $d$-dimensional space $(d \in \mathbb{N})$ defined as
$$\mathbb{H}^{d}= \left\{(p_{1},p_{2},\cdots ,p_{d}) : \; p_{1},p_{2},\cdots ,p_{d} \in \mathbb{H}\right\}$$ is a right quaternionic Hilbert space with respect to the inner product $\langle \cdot, \cdot \rangle$ given by
 \begin{equation*}
     \left \langle (p_{1},p_{2},\cdots ,p_{d}), (q_{1},q_{2},\cdots ,q_{d})\right \rangle = \sum\limits_{\ell = 1}^{d}\overline{p_{\ell}}\;q_{\ell}, \; \text{ for all } p_{\ell},q_{\ell} \in \mathbb{H}, \; 1 \leq \ell \leq d.
 \end{equation*}
Note that every right quaternionic  Hilbert space $\mathcal {H}$ admits a subset $\mathcal{N}=\{e_\ell\}_{\ell \in \mathbb {N}}$, called the Hilbert basis of $\mathcal {H}$. This means that for $e_{\ell}, e_{t} \in \mathcal{N}$ we have 
\[
\langle e_{\ell}, e_{t}\rangle = \left\{ \begin{array}{cc} 
1 & \mbox{if}\; t= \ell;\\
&\\
0 & \mbox{if}\; t\neq \ell
\end{array}\right. 
\]
and the set $\left\{\sum\limits_{\ell = 1}^{d} e_{\ell}q_{\ell} : \; e_{\ell} \in \mathcal{N}, \; q_{\ell}  \in \mathbb{H}, \; d \in \mathbb{N} \right\}$ is dense in $\mathcal {H}.$ Furthermore, every $x \in \mathcal {H} $ can be uniquely decomposed as 
$$x = \sum_{e_{\ell} \in \mathcal{N}} e_{\ell} \langle e_{\ell} , x \rangle,$$ where the series $ \sum\limits_{e_{\ell} \in \mathcal{N}}  \langle e_{\ell} , x \rangle $ converges absolutely in $\mathcal H$ (see \cite[Proposition 2.6]{GMP}).\\
If $\mathcal{H}$ is a separable right quaternionic Hilbert space and $T \colon \mathcal{H} \to \mathcal{H}$ is a map, satisfying 
$$T(xp+y)=T(x)p+y, \; \text{ for every } x,y \in \mathcal{H}, \; p \in \mathbb{H},$$
then $T$ is called as `quaternionic (right) linear operator'. The various aspects of complex linear operators are generalised in this context (see \cite{GMP, Zhang 1997}). If  $\mathcal{N} = \{e_\ell\}_{\ell \in \mathbb {N}}$ be a Hilbert basis of $\mathcal {H},$ then for any $q \in \mathbb {H}$, the left multiplication operator $L_{q} \colon \mathcal {H} \to \mathcal{H}$ with respect to $\mathcal{N}$ is defined by
    $$L_{q}( x )=\sum_{\ell \in \mathbb {N}} e_{\ell}q\langle e_{\ell}, x\rangle, \; \text{ for every } x \in \mathcal{H}.$$
Here $L_{q}$ is a quaternionic (right) linear operator and the adjoint is given by $L_{q}^{\ast} = L_{\overline{q}}$ (see \cite{GMP}). In particular, for $m \in \mathbb{S}$, $L_{m}$ is an anti self-adjoint unitary operator. \\
\section{Semilinear operators on quaternionic Hilbert spaces}
The notion of semilinear operators between complex or quaternionic vector spaces is defined in \cite{Artin, Bourbaki, DLM, Jacobson, Porteous, Sharma, SA, Taylor}. This definition involves the automorphisms and anti-automorphisms of the base field $\mathbb{C}$ or the division ring $\mathbb{H}$. As there are only two automorphisms of $\mathbb{C}$ which are $z \mapsto z$ and $z \mapsto \overline{z},$ it turns out that a semilinear map between two complex Hilbert spaces is either a linear or an antilinear (conjugate linear) operator and both of the cases are well studied in the literature. Whereas, in the case of quaternions, there are infinitely many automorphisms and anti-automorphisms. So the collection of semilinear operators on quaternionic Hilbert space is not finite. 

To define the notion of semilinear operators between any two right quaternionic Hilbert spaces, we need to classify the automorphisms of $\mathbb{H}$. 
For any $s \in \mathbb{H}\setminus \{0\}$, if we define the maps $\sigma_{s}\colon \mathbb{H} \to\mathbb{H}$ as
\begin{equation*}
  \sigma_{s}(q)=s^{-1}qs,  \text{ for every } q \in \mathbb{H},
\end{equation*}
then $\sigma_{s}$ is an automorphism i.e., $\sigma_{s}(pq) = \sigma_{s}(p) \sigma_{s}(q)$ for every $p,q \in \mathbb{H}.$ 
In fact, any automorphism  of $\mathbb{H}$ is given by $\sigma_{s},$ 
for some $s \in \mathbb{H}\setminus\{0\}$ (see \cite{LK, LK 2023, Porteous}).  Now we give a formal definition of semilinear operator on right quaternionic Hilbert space. 
\begin{definition}\label{Defn: semilinear}
    Let $\mathcal{H}_{1}, \mathcal{H}_{2}$ be  right quaternionic Hilbert spaces. 
    An additive operator $A \colon \mathcal{H}_{1} \to \mathcal{H}_{2}$ is said to be quaternionic right semilinear operator from $\mathcal{H}_{1}$ to $\mathcal{H}_{2}$, if there exist an automorphism $\sigma_{s}$ of $\mathbb{H}$ such that 
    \begin{equation*}
    A(xq+y) = A(x)\sigma_{s}(q) +A(y) = A(x)s^{-1}qs +A(y),
\end{equation*}
for all $x,y \in \mathcal{H}_{1}$ and $q \in \mathbb{H}.$
Any semilinear operator $A$ uniquely determines the automorphism $\sigma_{s}$ with respect to which it is semilinear, unless it is a zero map (see \cite[Page $72$]{Porteous}). In view of this, we regard semilinear operator $A$ as \textbf{``$s$-semilinear"}. 
Further, $A$ is said to be bounded if there exist $\lambda > 0$ satisfying, 
\begin{equation*}
    \|A(x)\| \leq \lambda \|x \|  \; \text{ for every } x\in \mathcal{H}_{1}.
\end{equation*}
Since every automorphism of $\mathbb{H}$ is isometry (norm preserving map), it follows that $A$ is continuous  if and only if it is  bounded (see \cite{DLM}).
\end{definition}  
\begin{remark}\label{right to left semilinear}
   The notion of semilinear operator is defined from right quaternionic Hilbert space to left quaternionic Hilbert space through anti-automorphisms of the division ring $\mathbb{H}$ (see \cite[Chapter $10$]{Porteous}). For any $u \in \mathbb{H}\setminus \{0\}$, if we define the map $\tau_{u} \colon \mathbb{H} \to \mathbb{H}$ as
\begin{equation*}
  \tau_{u}(q)=u^{-1}\overline{q}u, \;  \text{ for every } q \in \mathbb{H},
\end{equation*}
then $\tau_{u}$ is an anti-automorphism i.e., 
$$\tau_{u}(pq) = u^{-1}\overline{pq}u = u^{-1}\overline{q} \; \overline{p}u = (u^{-1}\overline{q}u)(u^{-1}\overline{p}u) = \tau_{u}(q) \tau_{u}(p),$$  
for every $p,q \in \mathbb{H}.$ In fact, any anti-automorphism  of $\mathbb{H}$ is given by $\tau_{u},$ 
for some $u \in \mathbb{H}\setminus\{0\}$ (see \cite{LK, LK 2023, Porteous}). Let $\mathcal{H}$ be a right quaternionic Hilbert space and $\mathcal{K}$ be a left quaternionic Hilbert space. An additive operator $B \colon \mathcal{H} \to \mathcal{K}$ is said to be quaternionic right to left semilinear operator (or simply semilinear operator) from $\mathcal{H}$ to $\mathcal{K}$, if there exist an anti-automorphism $\tau_{u}$ of $\mathbb{H}$ such that 
    \begin{equation*}
    B(xq+y)=\tau_{u}(q)B(x) + B(y) = u^{-1}\overline{q}u B(x) + B(y), 
\end{equation*}
for all $x,y \in \mathcal{H}$ and $q \in \mathbb{H}.$ Such operators $B$ satisfy all the properties described in Definition \ref{Defn: semilinear}, for instance $B$ uniquely determines the anti-automorphism $\tau_{u}$ and $B$ is continuous if and only if it is bounded (see \cite{DLM, Porteous}).
\end{remark}
Note that semilinear operators from left quaternionic Hilbert space to right quaternionic Hilbert space can be defined analogous to the notion given in Remark \ref{right to left semilinear}. Next, we give an example of continuous quaternionic right to left semilinear operator, which is well known in the literature.
\begin{example}
    Let $\mathcal{H}$ be a right quaternionic Hilbert space and $\mathcal{H}^{\ast}$ denote the class of $\mathbb{H}$-valued bounded (right) linear functionals on $\mathcal{H}.$ Then the map $\mathbb{H}\times\mathcal{H}^{\ast} \ni (q, \varphi) \mapsto q\cdot \varphi \in \mathcal{H}^{\ast}$, where  $(q \cdot \varphi) (u) = q \varphi (u)\; \text{for all}\; u \in \mathcal{H}$, gives a left $\mathbb{H}$-module structure on $\mathcal{H}^{\ast}$.
    By the quaternionic version of Riesz representation theorem (see \cite[Theorem 2.8]{GMP}) the map $J \colon \mathcal{H} \to \mathcal{H}^{*}$ defined by
    $$J(x)=\varphi_{x}, \text{ for all } x \in \mathcal{H}, $$
    is a bijective map. Here $\varphi_{x}(\cdot) = \langle x,\; \cdot \rangle$ is a bounded (right) linear functional on $\mathcal{H}.$ Using this, we see that $\mathcal{H}^{*}$ is a left quaternionic Hilbert space with respect to the inner product 
    $$\langle J(x), J(y) \rangle := \langle y, x \rangle \text{ for any } x,y \in \mathcal{H}.$$ 
    Now if we consider anti-automorphism $\tau_{1}(q) = \overline{q}$ on $\mathbb{H},$ then for each $x,y \in \mathcal{H}$ we see that
    \begin{align*}
        J(xq+y)(u) = \varphi_{xq+y}(u) = \langle xq+y, u \rangle = \overline{q} \langle x, u \rangle + \langle y, u \rangle = (\overline{q} \varphi_{x} + \varphi_{y})(u), 
    \end{align*}
    for all $u \in \mathcal{H}.$ It follows that
$J(xq+y)  = \tau_{1}(q) J(x) + J(y), \text{ for all } x,y \in \mathcal{H}.$  Since $J$ is an isometry, we conclude that $J$ is a continuous quaternionic right to left semilinear operator from $\mathcal{H}$ to $\mathcal{H}^{*}$. 
\end{example}
    Now we concentrate on developing the notion of ``antilinear operators" on right quaternionc Hilbert spaces. The initial attempt was made in the work of C.S. Sharma \cite{Sharma}. So it is our interest to study the class of $s$-semilinear operators such that the product of any two $s$-semilinear operator is a quaternionic (right) linear operator. These operators often found several applications in the literature, for instance see \cite{Adler, ES, Huang, KS, MO, Porteous, Sharma, SA}. Let $s\in \mathbb{H}\setminus \{0\}$ and $A$ be a non-zero  $s$-semilinear operator. It is clear that  $R\colon \mathcal{H} \to \mathcal{H}$  defined by $R(x)=xs,$ for every $x \in \mathcal{H}$ is $s$-semilinear operator. Since $A$ is non-zero, then 
    \begin{align*}
        AR \; \text{is quaternionic (right) linear} &\Leftrightarrow A(x)sq = A(x)s^{-1}qs^{2},\; \text{for all}\; x \in \mathcal{H}, q \in \mathbb{H}\\
        &\Leftrightarrow sq = s^{-1}qs^{2},\; \text{ for all } \; q \in \mathbb{H}.
    \end{align*}        
This means that $s^{2}$ is in the center of $\mathbb{H}$, so $s^{2} \in \mathbb{R}.$ Now combining the fact that $s=\alpha +\beta m$ for some $\alpha,\beta \in \mathbb R, \; m\in \mathbb S$ and $s^2\in \mathbb R,$ we get that $s$ is either real or purely imaginary quaternion. \\

\noindent {\bf Case 1:}\; If $s\in \mathbb {R}$ then $s$-semilinear operators are precisely the quaternionic (right) linear operators and the class of all continuous $s$-semilinear operators on $\mathcal{H}$ coincides with $\mathcal{B}(\mathcal{H}),$ the class of all bounded quaternionic (right) linear operators on $\mathcal{H}.$ The numerical range of such maps has been studied by various authors (see \cite{ GMP, Santhosh, Zhang 1997} and references therein). \\

\noindent{\bf Case 2:} If $s$ is a purely imaginary quaternion then
\begin{equation*}
    A(xq)=A(x)s^{-1}qs=A(x)\frac{\overline{s}}{|s|^{2}}qs = A(x)\left(\frac{-s}{|s|}\right)q \left(\frac{s}{|s|}\right),
\end{equation*}
for every $x\in \mathcal{H}$ and $q\in \mathbb{H}.$ By letting $m=-\frac{s}{|s|} \in \mathbb{S},$ we conclude that $ A(xq ) = A(x)mq\overline {m}.$ In other words, $A$ is $m$-semilinear operator. \\

In this article, we consider the class of all $m$-semilinear operators (for some fixed $m \in \mathbb{S}$) on a right quaternionic Hilbert space $\mathcal{H}$, and our interest is to study the numerical range of such operators. For convenience, from now onwards we use the terms quaternionic Hilbert  space and quaternionic linear operator in place of right quaternionic  Hilbert space and quaternionic (right) linear operator, respectively. Further, we reserve the notation $\mathcal{H}$ to denote a separable quaternionic Hilbert space, unless it is mentioned specifically.
The following theorem describes that an $m$-semilinear operator is uniquely determined by $m$, in the sense that it cannot be $v$-semilinear for any $v\neq \pm m.$

\begin{theorem}\label{unique antilinearity}
If $A \colon \mathcal{H} \to \mathcal{H}$ is a non zero $m$-semilinear operator, then $A$ cannot be $v$-semilinear for any $v \in \mathbb {S} \setminus\{\pm{m}\}$.
\end{theorem}
\begin{proof}
Let $v \in \mathbb{S}\setminus \{\pm{m}\}$. Assume that $A$ is also $v$-semilinear and choose $x\in \mathcal H$ such that $A(x) \neq 0,$ then for any $p\in \mathbb {H}$ we have
\begin{equation*}
    A(xp)= A(x)mp\overline{m} = A(x)vp\overline{v}.
\end{equation*} 
Since $A(x)\neq 0,$ we see that $mp\overline{m} =vp\overline{v},$ for any $p\in \mathbb{H}.$  This implies that $\overline{v}m$ is in the center of $\mathbb{H}$ and so, $\overline{v}m \in \mathbb R.$ Since $|\overline{v}m|=1$, we see that $\overline{v}m= \pm 1.$ Thus multiplying by $v$ on both sides will yield   $v= \pm m$,  which is a contradiction. Therefore, $A$ can not be $v$-semilinear.
\end{proof}
It is clear from the definition that every $m$-semilinear operator on $\mathcal{H}$ is  $`-m$'-semiilinear operator. In the view of Theorem \ref{unique antilinearity}, we denote $m$-semilinear operator by $A_{m}$ and the collection of all bounded (or continuous) $m$-semilinear operators on $\mathcal {H}$ by $\mathcal{B}_{m}(\mathcal{H})$. It follows from Remark \ref{rmk: antilinear} that $\mathcal{B}_{m}(\mathcal{H})$ is a real Banach space with respect to the operator norm given by 
\begin{equation*}
    \|A_m\|=\sup \{\|A_m(x)\| \colon x\in \mathcal {H}, \|x\|=1\}.
\end{equation*}
Here $\mathcal{B}_{m}(\mathcal{H})$ is not an algebra (see Remark \ref{rmk: antilinear}).
\begin{remark}\label{rmk: antilinear}
\begin{enumerate}
    \item [$(1)$] The sum of $m$-semilinear operators is $m$-semilinear, whereas the product of two $m$-semilinear operators is a quaternionic linear operator. 
    \item [$(2)$] Let $m,n \in \mathbb{S}$ be such that $mn = -nm$ then the product of $m$-semilinear and $n$-semilinear operators is $mn$-semilinear operator.
    \item [$(3)$] The product of quaternionic linear operator with $m$-semilinear operator is again an $m$-semilinear operator.
\end{enumerate} 
\end{remark}
\begin{example}\label{m-antilinear}
Let $d \in \mathbb{N}.$ Define $A_{i}:\mathbb{H}^d \to \mathbb{H}^d$ as
\begin{equation*}
    A_{i}(p_1,p_2, \cdots ,p_d)= (ip_1\overline{i},ip_2\overline{i}, \cdots ,ip_d\overline{i}),
\end{equation*}
 for every \(p_1,p_2, \cdots ,p_d \in \mathbb H\). Then for any $q \in \mathbb{H}$ we have 
 \begin{align*}
     A_{i}((p_1,p_2, \cdots ,p_d)\cdot q) = (ip_1 q\overline{i},ip_2 q \overline{i}, \cdots ,ip_d q \overline{i}) = \left(ip_1 \overline{i} (iq\overline{i}),ip_2\overline{i} (iq\overline{i}) , \cdots ,ip_d \overline{i} (iq\overline{i})\right) = A_{i}(p_1,p_2, \cdots ,p_d) \;  iq\overline{i}.
 \end{align*}
This shows that $A_{i}$ is an $i$-semilinear operator. We extend this idea to construct an $m$-semilinear operator (for $m \in \mathbb{S}$) on a separable quaternionic Hilbert space $\mathcal{H}.$
Let $\{e_{\ell}: \ell\in \mathbb N\} $ be a Hilbert basis of $\mathcal H$. The operator $A_{m}:\mathcal H \to \mathcal H$ defined by 
\begin{equation*}
    A_{m}(x)= \sum_{\ell\in \mathbb N}e_{\ell}\langle e_{\ell}m,xm \rangle, \; \text{for every}\; x \in \mathcal{H}
\end{equation*}
is an $m$-semilinear operator. This is because, for any $p \in \mathbb{H}$ we get 
\begin{align*}
    A_{m}(x p) & = \sum_{\ell\in \mathbb N}e_{\ell}\langle e_{\ell}m,xpm \rangle = \sum_{\ell\in \mathbb N}e_{\ell}\langle e_{\ell}m,xm(\overline{m}pm) \rangle = A_{m}(x)\; mp\overline{m}. 
\end{align*}
\end{example}

\subsection{Properties of $m$-semilinear operator}
We introduce an important subclass of bounded $m$-semilinear operators, which we call as $m$-conjugations. This class plays a vital role in understanding $m$-semilinear operators in general.  

\begin{definition}\label{m-conjugation}
 We call a map $J_{m} \in \mathcal{B}_{m}(\mathcal{H})$ as $m$-conjugation if
\begin{equation*}
J_{m}^2 = I_{\mathcal{H}} \; \text{ and } \;\langle J_{m} (x), J_{m} (y) \rangle = \overline{m}\langle x,y \rangle m,\; \text{for every } x,y \in \mathcal{H}.
\end{equation*}
Here, $I_{\mathcal{H}}$ denotes the identity operator on $\mathcal{H}.$ From now onwards, we use the notation $J_{m}$ to denote an arbitrary $m$-conjugation on $\mathcal{H}$. Note that $J_{m}$ is a norm preserving $m$-semilinear map. That is, for any $x \in \mathcal{H}$, we have
\begin{align*}
    \|J_{m}(x)\|^{2} = \big\langle J_{m}(x), J_{m}(x) \big\rangle = \overline{m} \langle x, y \rangle m =\big\langle xm, xm \big\rangle = \|xm\|^{2} = \|x\|^{2}. 
\end{align*}
\end{definition}
Note that if a map $A \colon \mathcal{H} \to \mathcal{H}$ is quaternionic linear ($m$-semilinear) operator, then $AJ_{m}$ and $J_{m}A$ are $m$-semilinear (quaternionic linear) operators for any conjugation $J_{m}$ on $\mathcal{H}.$ 
\begin{example}\label{standard conjugation}
   Let $m \in \mathbb{S}$ and $d\in \mathbb{N}.$ We define $S_{m}\colon \mathbb{H}^{d} \to \mathbb{H}^{d} $ by
\begin{equation}\label{standard m-conjugation}
    S_{m}(p_{1},p_{2},\cdots,p_{d})= (mp_{1}\overline{m},mp_{2}\overline{m},\cdots,mp_{d}\overline{m}),  
\end{equation}
for every $ p_{1},p_{2},\cdots,p_{d} \in \mathbb {H}.$  Clearly, $S_{m} \in \mathcal{B}_{m}(\mathbb{H}^{d})$ with $S_{m}^{2}=I_{\mathcal{H}}$ and for any $p_{\ell}, q_{\ell} \in \mathbb{H}$, \;$\ell = 1,2,\cdots d,$ we have
\begin{align*}
    \big\langle S_{m} (p_{1}, p_{2}, \cdots, p_{d}), S_{m}(q_{1}, q_{2}, \cdots, q_{d})\big\rangle &= \sum\limits_{\ell =1}^{d} \overline{\big( mp_{\ell}\overline{m}\big)} \; \big( mq_{\ell}\overline{m}\big) = m \Big( \sum\limits_{\ell =1}^{d} \overline{p_{\ell}} q_{\ell} \Big) \overline{m}.
\end{align*}
This shows that $S_{m}$ is an $m$-conjugation. 

\end{example}

\begin{remark}\label{graphical geometric representation}
    The operator $S_{m}$ defined in Equation \eqref{standard m-conjugation} is indeed a reflection on $\mathbb{H}^{d}$ about $\mathbb{C}_{m}^{d}$. For a better understanding we discuss the geometric behaviour of $S_{i}$ when $d=1.$ Since $\mathbb{H}$ is a quaternionic Hilbert space with inner product $\left \langle \cdot , \cdot \right \rangle$ defined by $\left \langle p , q \right \rangle = \overline{p}q$ for every $p,q \in \mathbb{H},$ we can consider it as a complex Hilbert space with the scalar multiplication same as right multiplication and the inner  product $\left \langle \cdot , \cdot \right \rangle _{\mathbb{C}}$ on $\mathbb{H}$ defined as
    \begin{equation*}
     \left \langle p , q \right \rangle _{\mathbb{C}} = \frac{1}{2}\left(\overline{p}q+\overline{\overline{p}q}\right)-\frac{1}{2}\left(\overline{p}qi+\overline{\overline{p}qi} \right)i 
    \end{equation*}
    for every $p,q \in \mathbb{H}$ (see \cite[Section $2$]{V}). We denote this complex Hilbert space by $\mathbb{H}_{\mathbb{C}}$ and $\left \langle p , q \right \rangle _{\mathbb{C}} = \left \langle p , q \right \rangle$ for every $p,q \in \mathbb{C}.$ Using the fact that for every $q \in \mathbb{H}$ there is a unique expression $q=c_{1}+c_{2}j,$ where $c_{1},c_{2} \in \mathbb{C},$ we have the following decompsition:
    $$\mathbb{H}_{\mathbb{C}} = \mathbb{C} \oplus \mathbb{C}j.$$
    Here $\mathbb{C}$ and $\mathbb{C}j$ are closed subspaces of $\mathbb{H}_{\mathbb{C}}.$  Now define $T \colon \mathbb{H}_{\mathbb{C}} \to \mathbb{H}_{\mathbb{C}}$ by $$T(c_{1}+c_{2}j)=c_{1}-c_{2}j, \; \text{ for every } c_{1},c_{2} \in \mathbb{C}.$$ Then for any $z \in \mathbb{C}$ we see that 
\begin{align*}
T(z)=z, \; \text{ and } \; T(zj)=-zj.
\end{align*}
It follows that $S_{i}(q)=T(q)$ for any $q \in \mathbb{H}=\mathbb{H}_{\mathbb{C}}$ and so $S_{i}$ can be thought of as a reflection on $\mathbb{H}$ about the complex plane $\mathbb{C}.$ 



\end{remark}

By generalizing the construction of $m$-conjugation given in Example \ref{standard conjugation}, one can see that the map $x \mapsto L_{m}(x)\overline{m}$ is an $m$-conjugation on a separable quaternionic Hilbert space $\mathcal{H}.$ We prove that any $m$-conjugation on $\mathcal{H}$ must be of this form (see Theorem \ref{conjugation}). Let $J_{m}$ be an $m$-conjugation on $\mathcal{H}$ and define
\begin{equation}\label{complex subspaces}
\mathcal{H}_{+}^{J_{m}} := \left\{x \in \mathcal{H} : \; J_{m}(x)= x\right\} \; \text{ and } \; \mathcal{H}_{-}^{J_{m}} := \left\{x \in \mathcal{H} : \; J_{m}(x)= -x\right\}.
\end{equation}
Suppose $n \in \mathbb{S}$ such that $mn=-nm,$ then from Equation \eqref{complex subspaces} we have that 
\begin{equation}\label{opposite containment}
    x \in \mathcal{H}_{+}^{J_{m}} \; \text{ if and only if } \; xn \in \mathcal{H}_{-}^{J_{m}}.
\end{equation}
We begin by proving the following lemma. 
\begin{lemma}\label{Hilbert basis}
    For an m-conjugation $J_{m}$ on $\mathcal {H}$, we have the following:
    \begin{enumerate}
        \item [$(1)$] As a $\mathbb{C}_{m}$-Hilbert space, $$\mathcal{H} = \mathcal{H}^{J_{m}}_{+} \oplus \mathcal{H}^{J_{m}}_{-}.$$
        \item [$(2)$] There exists a Hilbert basis $\mathcal{N} = \{e_{\ell} \colon \ell \in \mathbb{N}\}$ of \(\mathcal {H}\) such that $J_m(e_{\ell})=e_{\ell},$ for all $\ell \in \mathbb{N}.$
    \end{enumerate}
\end{lemma}
\begin{proof} Proof of $(1) :$  Firstly, we show that $\mathcal{H}_{\pm}^{J_{m}} \neq \{0\}.$ Let $x\in \mathcal{H}\setminus\{0\},$ then
\begin{align*}
    J_{m}(x+J_{m}(x))=J_{m}(x)+{J_{m}}^{2}(x) = J_{m}(x)+x.
\end{align*}
This means that $x+J_{m}(x) \in \mathcal{H}_{+}^{J_{m}}$ and $(x+J_{m}(x))n \in 
\mathcal{H}_{-}^{J_{m}}.$ If $x+J_{m}(x) \neq 0,$ then $\mathcal{H}_{+}^{J_{m}} \neq \{0\}$  and by Equation \eqref{opposite containment}, $\mathcal{H}_{-}^{J_{m}}\neq \{0\}.$ If $x+J_{m}(x) = 0,$ then  $x \in \mathcal{H}_{-}^{J_{m}}$ and hence $xn \in \mathcal{H}_{+}^{J_{m}}.$ This shows that $\mathcal{H}^{J_{m}}_{\pm} \neq \{0\}.$ 

Note that, $\mathcal{H}$ can be treated as $\mathbb{C}_{m}$-Hilbert space with the scalar multipliction same as right multiplication in $\mathcal{H}$ and the inner product $ \left \langle \cdot , \cdot \right \rangle _{\mathbb{C}_{m}} $ given by 
\begin{equation*}
    \left \langle x, y \right \rangle _{\mathbb{C}_{m}} := \frac{1}{2}\left(\left \langle x, y \right \rangle +  \overline{\left \langle x, y \right \rangle}\right) - \frac{1}{2}\left(\left \langle x, y \right \rangle m +  \overline{\left \langle x, y \right  \rangle m}\right)m. 
\end{equation*}
When we consider $\mathcal{H}$ as a $\mathbb{C}_{m}$-Hilbert space, we denote it by  $\mathcal{H}_{\mathbb{C}_{m}}.$ If $x,y \in \mathcal{H}^{J_{m}}_{+}$ and $\alpha +\beta m \in \mathbb{C}_{m}$, then 
$$ J_{m}(x (\alpha+ \beta m)+y) = J_{m}(x) m (\alpha+ \beta m)\overline{m} + J_{m}(y) = x (\alpha + \beta m) + y.$$
This shows that $\mathcal{H}^{J_{m}}_{+}$ is a subspace of $\mathcal{H}_{\mathbb{C}_{m}}.$ Similarly, $\mathcal{H}^{J_{m}}_{-}$ is also a subspace of $\mathcal{H}_{\mathbb{C}_{m}}.$ Moreover, if $x,y \in \mathcal{H}_{+}^{J_{m}} (\text{ or } \mathcal{H}_{-}^{J_{m}})$ we get
    \begin{equation*}
    \langle x, y\rangle = \langle J_{m}(x), J_{m}(y) \rangle ={m} \langle x, y\rangle \overline{m}. 
    \end{equation*} 
Equivalently, $ \langle x, y\rangle m =m\langle x, y\rangle$. This implies that $\langle x, y\rangle = {\langle x, y\rangle}_{\mathbb{C}_{m}} \in \mathbb C_{m},$ whenever $x,y \in \mathcal{H}_{+}^{J_{m}} (\text{ or } \mathcal{H}_{-}^{J_{m}}).$ Further, we define ($\mathbb{C}_{m}$-linear) orthogonal projections  $P_{\pm} (x) = \frac{1}{2} \big(x\pm J_{m}(x)\big)$ for  $x \in \mathcal{H}_{\mathbb{C}_{m}}$, with the range $R(P_{\pm}) = \mathcal{H}^{J_{m}}_{\pm}.$ As a result $\mathcal{H}_{\pm}^{J_{m}}$ are closed subspaces of $\mathcal{H}_{\mathbb{C}_{m}}$ and the inner product $ \left \langle \cdot , \cdot \right \rangle$  coincides with  $ \left \langle \cdot , \cdot \right \rangle _{\mathbb{C}_{m}} $ on $\mathcal{H}_{\pm}^{J_{m}}.$ Since $\mathcal{H}_{+}^{J_{m}} \cap \mathcal{H}_{-}^{J_{m}} = \{0\}$ and  there is a unique representation $x = P_{+}(x) + P_{-}(x),$ for any $x \in \mathcal{H}$, we conclude that 
$$\mathcal{H} = \mathcal{H}^{J_{m}}_{+} \oplus \mathcal{H}^{J_{m}}_{-}.$$
\noindent Proof of $(2) :$ Since $\mathcal{H}_{+}^{J_{m}}$ is a separable $\mathbb{C}_{m}$-Hilbert space. Then there exists some orthonormal basis of $\mathcal{H}_{+}^{J_{m}},$ say $\mathcal{N} = \{e_{\ell} \colon \ell \in \mathbb{N}\}.$ Clearly, $J_{m}(e_{\ell})=e_{\ell}$ for every $\ell \in \mathbb{N}.$ Let $n \in \mathbb{S}$ be chosen such that $mn=-nm$. Since the map $ x \mapsto xn$ is a well–defined isometric $\mathbb{C}_{m}$-antilinear isomorphism from $\mathcal{H}_{+}^{J_{m}}$ to $\mathcal{H}_{-}^{J_{m}}$, we see that $\{e_{\ell}n \colon \ell \in \mathbb{N}\} \subset \mathcal{H}_{-}^{J_{m}}$ is an orthonormal set. Also, for any $x \in \mathcal{H}_{-}^{J_{m}}$, we have $xn \in \mathcal{H}^{J_m}_{+}$ and 
\begin{align*}
    x = (xn)\overline{n} = \left(\sum\limits_{\ell \in \mathbb N}e_{\ell} \langle e_{\ell}, xn \rangle _{\mathbb{C}_{m}}\right) \overline{n} = \left(\sum\limits_{\ell \in \mathbb N}e_{\ell} \langle e_{\ell}, xn \rangle \right) \overline{n} = \sum\limits_{\ell \in \mathbb N}e_{\ell} \langle e_{\ell}, x \rangle = \sum\limits_{\ell \in \mathbb N}e_{\ell}n \langle e_{\ell}n, x \rangle = \sum\limits_{\ell \in \mathbb N}e_{\ell}n \langle e_{\ell}n, x \rangle _{\mathbb{C}_{m}}.
\end{align*}
This implies that $\{e_{\ell}n \colon \ell \in \mathbb{N}\}$ is an orthonormal basis of $\mathcal{H}_{-}^{J_{m}}.$ Finally, for any $x\in \mathcal{H}$ we see that
\begin{align*}
   x =  P_{+}(x) + P_{-}(x) = \sum\limits_{\ell \in \mathbb N}e_{\ell} \langle e_{\ell}, P_{+}(x) \rangle _{\mathbb{C}_{m}} + \sum\limits_{\ell \in \mathbb N}e_{\ell}n \langle e_{\ell}n, P_{-}(x) \rangle _{\mathbb{C}_{m}} &= \sum\limits_{\ell \in \mathbb N}e_{\ell} \langle e_{\ell}, P_{+}(x) \rangle + \sum\limits_{\ell \in \mathbb N}e_{\ell}n \langle e_{\ell}n, P_{-}(x) \rangle \\ &= \sum\limits_{\ell \in \mathbb N}e_{\ell} \langle e_{\ell}, P_{+}(x) \rangle + \sum\limits_{\ell \in \mathbb N}e_{\ell} \langle e_{\ell}, P_{-}(x) \rangle \\
   & = \sum\limits_{\ell \in \mathbb N}e_{\ell} \langle e_{\ell}, P_{+}(x) + P_{-}(x) \rangle\\
   & = \sum\limits_{\ell \in \mathbb N}e_{\ell} \langle e_{\ell}, x \rangle. 
\end{align*}
Hence $\mathcal{N}$ is a Hilbert basis of $\mathcal{H}$ satisfying $J_{m}(e_{\ell})=e_{\ell}.$
\end{proof}
\begin{remark} Let $mn = -nm.$ If $u \in \mathcal{H}^{J_{m}}_{+}$ and $v \in \mathcal{H}^{J_{m}}_{-}$ then $\langle u, vn \rangle \in \mathbb{C}_{m}$. This implies that
\begin{equation}\label{Equation: Orthogonality}
    \langle v, u \rangle = \overline{ \langle u, v \rangle } = \overline{\langle u, vn \rangle \overline{n}} = n \overline{ \langle u, vn \rangle } = \langle u, vn \rangle n = - \langle u, v \rangle.
\end{equation} 
For every $x \in \mathcal{H}$, we can write $x = P_{+}(x) + P_{-}(x)$ and by following Equation \eqref{Equation: Orthogonality}, we have $$\|x\|^{2} = \|P_{+}(x)\|^2 + \|P_{-}(x)\|^{2}.$$
\end{remark}
We now characterize $m$-conjugation operators on $\mathcal{H}.$
\begin{theorem}\label{conjugation}
Let $J_{m}$ be an $m$-conjugation on $\mathcal {H}.$ Then 
\begin{enumerate}
    \item [$(1)$] there is a Hilbert basis $\mathcal{N} = \{e_{\ell} \colon \ell \in \mathbb{N}\}$ of $\mathcal{H}$ such that 
    \begin{equation*}
    J_{m}(x) = L_{m}(x) \overline{m} = \sum_{\ell \in \mathbb N} e_{\ell} m\langle e_{\ell}, x\rangle \overline{m}.
    \end{equation*}
   \item [$(2)$] $J_{m}$ can be thought of as a reflection on $\mathcal{H}$ about $\mathcal{H}^{J_{m}}_{+}.$
\end{enumerate}
\end{theorem}
\begin{proof} Proof of $(1):$   It follows from Lemma \ref{Hilbert basis} that  there exists a Hilbert basis $\mathcal{N} = \{e_{\ell} \colon \ell \in \mathbb{N}\}$ of $\mathcal {H}$ such that $J_{m}(e_{\ell})=e_{\ell},$ for all $\ell \in \mathbb {N}.$ Therefore, for every $x\in \mathcal{H}$ we have
   \begin{equation*}
       J_{m}(x) = J_{m} \Big( \sum\limits_{\ell \in \mathbb{N}} e_{\ell} \langle e_\ell, x\rangle\Big) = \sum\limits_{\ell \in \mathbb{N}} J_{m}(e_{\ell}) m \langle e_\ell, x\rangle \overline{m} =  \sum_{\ell \in \mathbb N} e_{\ell} m\langle e_{\ell}, x\rangle \overline{m}.
   \end{equation*}
\noindent Proof of $(2):$ Corresponding to the $m$-conjugation $J_{m}$, we define a $\mathbb{C}_{m}$-linear operator $T_{J_m}:\mathcal{H}_{\mathbb{C}_{m}} \to \mathcal{H}_{\mathbb{C}_{m}}$ by 
\begin{equation*}
    T_{J_{m}}(x) = P_{+}(x) - P_{-}(x),\; \text{for every}\; x \in \mathcal{H}_{\mathbb{C}_{m}}.
\end{equation*}
Here, $T_{J_{m}}$ is a $\mathbb{C}_{m}$-linear, self-adjoint involutory map. Moreover, $T_{J_{m}}(u) = u$ for $u \in \mathcal{H}_{+}^{J_{m}}$ and $T_{J_{m}}(v) = -v$ for $v \in \mathcal{H}_{-}^{J_{m}}.$ Thus $T_{J_{m}}$ is a reflection on $\mathcal{H}_{\mathbb{C}_{m}}$ about the subspace $\mathcal{H}_{+}^{J_{m}}$. As $J_{m}(x)=T_{J_{m}}(x)$ for every $x \in \mathcal{H},$ we regard $J_{m}$ as a reflection on $\mathcal{H}$ about $\mathcal{H}_{+}^{J_{m}}.$
\end{proof}

 Now we introduce right multiplication by $m \in \mathbb{S}$ on $\mathcal{H}$ as the operator $R_{m}:\mathcal{H} \to \mathcal{H}$ defined by
$$R_{m}(x)=xm, \; \text{ for every } x \in \mathcal{H}.$$ It follows that $R_{m}$ is an $m$-semilinear operator satisfying, $
    R_{m}^{2} = - {I}_{\mathcal{H}}\;\;\;  \text{and }\; R_{m}T = TR_{m},\; \text {for any}\; T \in \mathcal{B}(\mathcal{H}).$
In the classical setup, a real linear operator on a complex Hilbert space can be written as a sum of complex linear and complex antilinear operators (see \cite[Subsection $2$]{HR}). Now, by using this map $R_{m}$, we show that similar decomposition is possible in terms of $m$-semilinear operators. 
\begin{remark} \label{Rmk: decomposition}
If $\mathcal{H}$ is a quaternionic Hilbert space and $T_{\mathbb{C}}$ is a complex linear operator  defined on $\mathcal{H}_{\mathbb{C}} (= \mathcal{H})$, then 
$$T_{_{\mathbb{C}}} = T+T_{i},$$
where $T := \frac{1}{2}\left(T_{\mathbb{C}}-R_{j}T_{\mathbb{C}}R_{j}\right)$ is quaternionic linear and $T_{i} :=  \frac{1}{2}\left(T_{\mathbb{C}}+R_{j}T_{\mathbb{C}}R_{j}\right)$ is $i$-semilinear opearator on $\mathcal{H}.$ Note that this decomposition is not unique as $R_{j}$ can be replaced by $R_{v}$, where $v \in \mathbb{S}$ such that $vi=-iv.$
 
Similarly, if $T_{\mathbb{R}}$ is a real linear operator on $\mathcal{H}$ then for any $m,n \in \mathbb{S}$ with $mn=-nm,$ we obtain the following decomposition.
$$T_{\mathbb{R}}=T+T_{m}+T_{n}+T_{mn}, \; \text{ where }$$
\begin{align*}
    &T= \frac{1}{4}\left(T_{\mathbb{R}}-R_{m}T_{\mathbb{R}}R_{m}-R_{n}T_{\mathbb{R}}R_{n}-R_{mn}T_{\mathbb{R}}R_{mn}\right) \text{ is quaternionic linear },\\
    &  T_{m}= \frac{1}{4}\left(T_{\mathbb{R}}-R_{m}T_{\mathbb{R}}R_{m}+R_{n}T_{\mathbb{R}}R_{n}+R_{mn}T_{\mathbb{R}}R_{mn}\right) \text{ is $m$-semilinear},\\
    & T_{n}= \frac{1}{4}\left(T_{\mathbb{R}}+ R_{m}T_{\mathbb{R}}R_{m}-R_{n}T_{\mathbb{R}}R_{n}+R_{mn}T_{\mathbb{R}}R_{mn}\right)\text{ is $n$-semilinear},\\
    & T_{mn}= \frac{1}{4}(T_{\mathbb{R}}+R_{m}T_{\mathbb{R}}R_{m}+R_{n}T_{\mathbb{R}}R_{n}-R_{mn}T_{\mathbb{R}}R_{mn}) \text{ is $mn$-semilinear}.
\end{align*} 
\end{remark}
 

Note that $R_{m}$ is not a $m$-conjugation operator.  However, by multiplying $R_{m}$ with any $m$-semilinear operator $A_{m}$, we derive several important properties and study the numerical range of $A_{m}$.  

\begin{proposition}\label{right multiplication operator}
    Let $m \in \mathbb{S}$, $A_{m} \in \mathcal{B}_{m}(\mathcal{H})$ and define $\Phi_{A_{m}} := A_{m} R_{m} \in \mathcal{B}(\mathcal{H}).$ Then the map $A_{m} \mapsto \Phi_{A_{m}}$ is a bijective real linear isometry from $\mathcal{B}_{m}(\mathcal{H})$ to $\mathcal{B}(\mathcal{H})$. In particular, if $J_{m} \in \mathcal{B}_{m}(\mathcal{H})$ is $m$-conjugation then $\Phi_{J_{m}} = L_{m}.$ 
\end{proposition}
\begin{proof}
    Since $A_{m}$ and $R_{m}$ are bounded $m$-semilinear operator, it follows that their product $\Phi_{A_m}=A_{m}R_{m}$ is a bounded quaternionic linear operator. Let $A_{m},\; A^{\prime}_{m} \in \mathcal{B}_{m}(\mathcal{H})$ and $r \in \mathbb{R}$, then $$\Phi_{A_{m}+rA^{\prime}_{m}} = (A_{m}+rA^{\prime}_{m}) R_{m} = \Phi_{A_{m}} + r\; \Phi_{A^{\prime}_{m}} $$
      and for every $x \in \mathcal{H}$, we see that $\|\Phi_{A_{m}}(x)\| = \|A_{m}R_{m}(x)\| = \|A_{m}(xm)\| = \|A_{m}(x)\|.$ Further, if $T \in \mathcal{B}(\mathcal{H})$ then $TR_{\overline{m}} \in \mathcal{B}_{m}(\mathcal{H})$ and $\Phi_{TR_{\overline{m}}} = T.$ We conclude that the map $A_{m} \mapsto \Phi_{A_{m}}$ is a bijective real linear isometry. 

    Suppose that $J_{m}$ is a $m$-conjugation on $\mathcal {H}$, then from Theorem \ref{conjugation} there exists some Hilbert basis $\{e_{\ell} \colon \ell \in \mathbb{N}\}$ of $\mathcal{H}$ such that
\begin{equation*}
    J_{m}(x) = \sum_{\ell \in \mathbb N} e_{\ell} m\langle e_{\ell}, x\rangle \overline{m}, \; \text{for all}\; x \in \mathcal{H}.
\end{equation*}
Then for any $x \in \mathcal{H},$ we get $$J_{m}(x) = \sum_{\ell \in \mathbb N} e_{\ell} m\langle e_{\ell}, x\rangle \overline{m} = \sum_{\ell \in \mathbb N} e_{\ell} m \langle e_{\ell}, -R_{m}(x)\rangle = -L_{m}R_{m}(x).$$ 
It follows that $J_{m} = -L_{m}R_{m}.$ Since $R_{m}^{2} = -I_{\mathcal{H}}$, we conclude that $\Phi_{J_{m}}=L_{m}.$
\end{proof}

\section{Numerical range of $m$-semilinear operators}
In this section we study the numerical range of bounded $m$-semilinear operators defined on a separable quaternionic Hilbert space $\mathcal{H}$, discuss the convexity of the numerical range of $m$-semilinear operators and illustrate its structure in various cases with examples.

Let $m, n \in \mathbb{S}$ be such that $mn = -nm.$ We recall that $\mathcal{B}_{m}(\mathcal{H})$ is the collection of all bounded $m$-semilinear operators on $\mathcal{H}.$ For $A_{m} \in \mathcal{B}_{m}(\mathcal{H})$, we define the (quaternionic) numerical range of $A_{m}$ as,
\begin{equation*}
W_{\mathbb H}(A_m)=\left\{ \langle x,A_m(x) \rangle \; : x\in \mathcal H \text{ and } \|x\|=1 \right\}.
\end{equation*}
In the case of complex antilinear operators on complex Hilbert space (of dimension at least $2$), the numerical range is always convex (see Corollary $2.2$ of \cite{KM}). However, the numerical range of $m$-semilinear operator is not necessarily convex (similar to the case of quaternionic linear operators (see \cite{Santhosh, Zhang 1997})). We give an example below.
\begin{example}\label{non convexity}
Let $A_{i}:\mathbb {H}^{2} \to \mathbb {H}^{2}$ be defined as
\begin{equation*}
  A_{i} (p,q) = (kpi, -qi),  
\end{equation*}
for every $p,q \in \mathbb{H}.$ Then $A_{i}$ is an $i$-semilinear operator. For $p,q \in \mathbb{H},$ we have   
\begin{equation}\label{inner product of (p,q) and A_i(p,q)}
\left \langle (p,q),A_{i}(p,q) \right \rangle = \langle  (p,q), (kpi, -qi)\rangle =\overline{p}kpi-\overline{q}qi = \left(\overline{p}kp-|q|^{2}\right)i. 
\end{equation} 
Notice that, $\overline{\overline{p}kp}=-\overline{p}kp$ and $|\overline{p}kp|=|p|^{2}.$ This implies that $\overline{p}kp = |p|^{2}v,$ where $v : = \frac{1}{|p|^{2}}\overline{p}kp \in \mathbb{S}.$ If we assume $v = v_{1}i+v_{2}j+v_{3}k,$ for some $v_{1},v_{2},v_{3} \in \mathbb{R}$, then from Equation \eqref{inner product of (p,q) and A_i(p,q)} we get that 
\begin{align*}
\left \langle (p,q),A_{i}(p,q) \right \rangle = -|q|^{2}i + |p|^{2}(-v_{1}-v_{2}k+v_{3}j).
\end{align*}
Further, if $|q|^{2}=r $ and $|p|^2 = 1-r$ for $0\leq r \leq 1$ then
\begin{equation*}
    \left \langle (p,q),A_{i}(p,q) \right \rangle = -ri + (1-r)(-v_{1}-v_{2}k+v_{3}j).
\end{equation*}
It follows that  
$$W_{\mathbb H}(A_{i}) \subseteq \big\{-ri + a + bj + ck : \; 0 \leq r \leq 1 \; \text{and} \; a^{2}+b^{2}+c^{2}=(1-r)^{2}\big\}.$$
Now we prove the reverse inclusion. Suppose $r=1,$ then $a=b=c=0$ and 
\begin{equation*}
    -i=\langle (0,1), A_{i}(0,1) \rangle \in W_{\mathbb H}(A_{i}).
\end{equation*}
Now consider $ 0 \leq r < 1$ and $a,b,c \in \mathbb {R}$ satisfying $a^{2}+b^{2}+c^{2}=(1-r)^{2},$ then there exists some $s \in \mathbb {H} \setminus \{0\}$ such that 
\begin{equation}\label{choice of (p,q)}
    s^{-1}ks=\frac{1}{(1-r)}(-ai+bk-cj).
\end{equation}
Following Equations \eqref{inner product of (p,q) and A_i(p,q)}, \eqref{choice of (p,q)} we obtain 
\begin{align*}
-ri + ai+bj+ck = -ri + (-ai+bk-cj)i &= -ri + (1-r)\left(\frac{1}{(1-r)}(-ai+bk-cj)\right)i \\
& = -ri + (1-r)(s^{-1}ks)i \\
& = \frac{(1-r)}{|s|^{2}}\cdot \overline{s}ks\; i - ri \\ 
&=\left \langle \left(\frac{\sqrt{(1-r)}}{|s|}\cdot s,\; \sqrt{r}\right),A_{i}\left(\frac{\sqrt{(1-r)}}{|s|}\cdot s,\; \sqrt{r}\right) \right \rangle .
\end{align*}
This implies that $-ri + ai+bj+ck \in W_{\mathbb H}(A_{i})$ and hence 
\begin{equation}\label{eq numerical range}
    W_{\mathbb H}(A_{i}) = \big\{-ri + a + bj + ck : \; 0 \leq r \leq 1 \; \text{and} \; a^{2}+b^{2}+c^{2}=(1-r)^{2}\big\}.
\end{equation}
Clearly, $1,-1 \in W_{\mathbb H}(A_{i})$ but $0 \notin W_{\mathbb H}(A_{i}).$ This means $W_{\mathbb H}(A_{i})$ is not convex. However, $W_{\mathbb H}(A_{i}) \cap H_{i}^{+}$ is a straight line joining $(1,0)$ and $(0,-1),$ which is convex.
The structure of $W_{\mathbb H}(A_{i})$ in various planes is drawn below.
\begin{figure}[H]
    \centering
    \begin{minipage}{0.48\textwidth} 
        \centering
        \includegraphics[height =4cm, width=\linewidth]{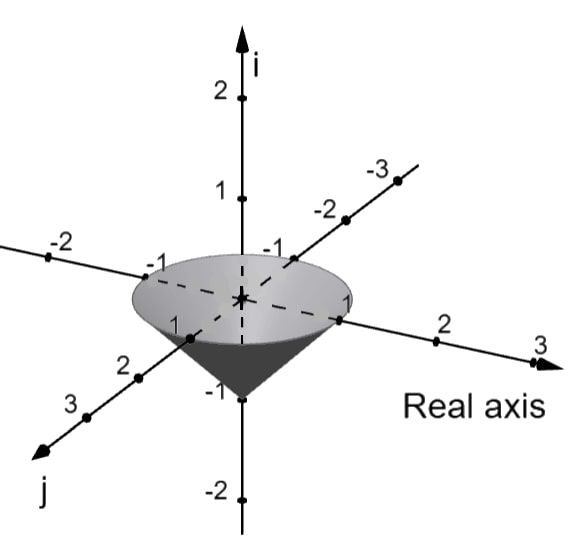}
        \caption{$W_{\mathbb {H}}(A_{i}) \cap span_{\mathbb{R}}\{1,i,j\}.$}
        \label{numerical range of A_i in the space of 1,i,j}
    \end{minipage} 
    \begin{minipage}{0.48\textwidth} 
        \centering
        \includegraphics[height =4cm, width=\linewidth]{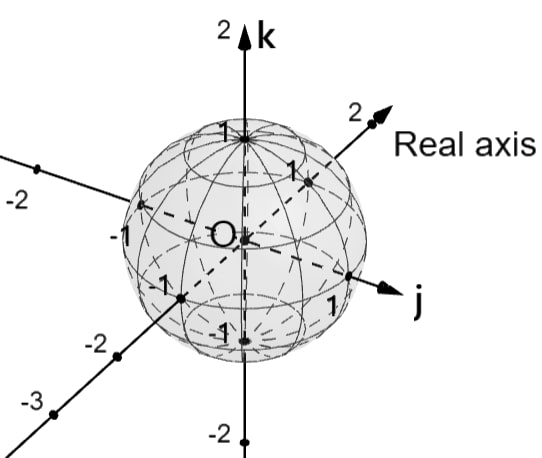}
        \caption{$W_{\mathbb {H}}(A_{i}) \cap  span_{\mathbb{R}}\{1,j,k\}.$}
        \label{numerical range of A_i in the space of 1,j,k}
    \end{minipage}
\end{figure}
\begin{figure}[H]
    \centering
    \begin{minipage}{0.33\textwidth} 
        \centering
        \includegraphics[height =4cm, width=\linewidth]{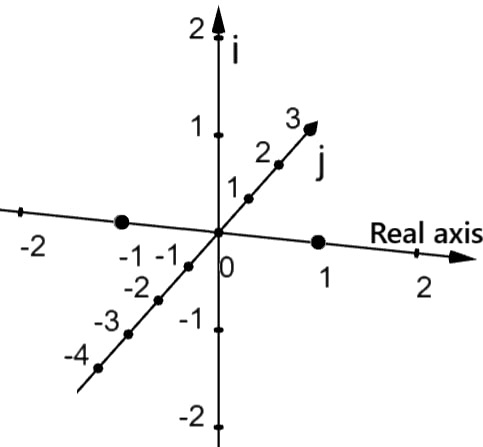}
        \caption{$W_{\mathbb {H}}(A_{i}) \cap \mathbb{R}.$}
        \label{numerical range of A_i in the real line}
    \end{minipage} 
    \begin{minipage}{0.32\textwidth} 
        \centering
        \includegraphics[height =4cm, width=\linewidth]{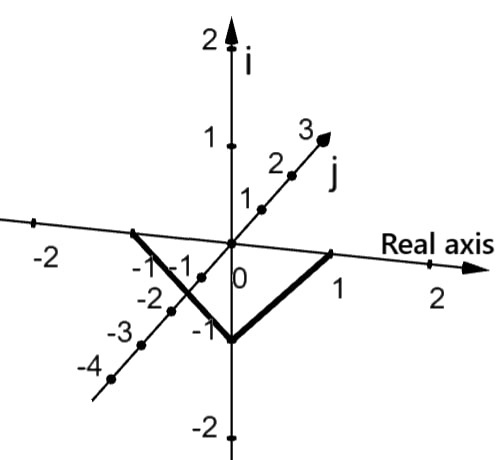}
        \caption{$W_{\mathbb {H}}(A_{i}) \cap  \mathbb{C}.$}
        \label{numerical range of A_i in the complex plane}
    \end{minipage}
    \begin{minipage}{0.33\textwidth} 
        \centering
        \includegraphics[height =4cm, width=\linewidth]{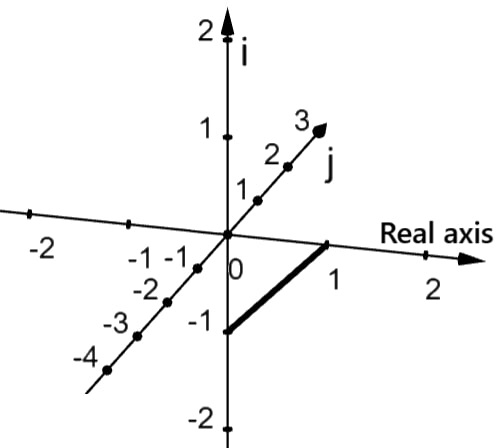}
        \caption{$W_{\mathbb {H}}(A_{i}) \cap H_{i}^{+}.$}
        \label{numerical range of A_i in the right half of complex plane}
    \end{minipage} 
\end{figure}
\end{example}
\begin{note}
We observe the following  from $\text{Example } \ref{non convexity}.$
\begin{enumerate}
    \item [$(1)$] Note that $0 \notin W_{\mathbb {H}}(A_{i}).$ This is in contrast to the case of complex antilinear operators (see \cite[Proposition $2.1$]{KM}).
    \item [$(2)$] As shown in Figure $\ref{numerical range of A_i in the complex plane}, \; W_{\mathbb {H}}(A_{i}) \cap \mathbb{C} = \big\{a-ib : \; b \in [0,1] \; \& \; a = \pm (1-b)  \big\}$ is symmetric about $Y$-axis, which is not convex. 
    \item [$(3)$] The numerical range $W_{\mathbb {H}}(A_{i})$ is not closed under equivalence classes. This is because  $-i \in W_{\mathbb {H}}(A_{i}),$ but  $i \notin W_{\mathbb {H}}(A_{i})$ (see Figures $\ref{numerical range of A_i in the space of 1,i,j}, \ref{numerical range of A_i in the complex plane}$).
\end{enumerate}
    Furthermore, $W_{\mathbb {H}}(A_{i})$ is star-shaped. This can be proved as below: let  $q \in W_{\mathbb{H}}(A_{i})$ then by Equation \eqref{eq numerical range}, $q = -ri + a + bj + ck$ for some $r \in [0,1]$ and $a,b,c \in \mathbb{R}$ satisfying $a^{2}+b^{2}+c^{2}=(1-r)^{2}.$ For every $t \in [0,1]$ we deduce that
\begin{align*}
    tq+(1-t)(-i) = t(-ri + a + bj + ck)+(1-t)(-i) &= -(tr + (1-t))i + t (a + bj + ck)\\
    &= -(1-t(1-r))i + ta + tbj + tck.
\end{align*}
Here $1-t(1-r) \in [0,1]$ and 
\begin{align*}
    (ta)^{2}+(tb)^{2}+(tc)^{2} = t^{2} (a^2+b^2+c^2) = \left[ t(1-r)\right]^2 = \left[1-(1-t(1-r))\right]^{2}.
\end{align*}
This shows that $tq+(1-t)(-i) \in W_{\mathbb {H}}(A_{i})$ for all $t \in [0,1].$ Thus $W_{\mathbb {H}}(A_{i})$ is star-shaped and $``-i"$ is in the star-center of $W_{\mathbb {H}}(A_{i}).$
\end{note}
We recall from Proposition \ref{right multiplication operator} that $\Phi_{A_{m}} = A_{m} R_{m}$ is a bounded quaternionic linear operator, for each $A_{m} \in \mathcal{B}_{m}(\mathcal{H})$. The following lemma infers that there is a homeomorphism between the numerical ranges $W_{\mathbb{H}}(A_{m})$ and $W_{\mathbb{H}}(\Phi_{A_{m}}).$ Through this observation, we study the geometric behavior of $W_{\mathbb{H}}(A_{m}).$ 
\begin{lemma}\label{numerical range of A_{m}}
    Let $A_{m} \in \mathcal{B}_{m}(\mathcal{H}).$ Then
    \begin{enumerate}
        \item [$(1)$] the numerical range $ W_\mathbb {H}(A_{m})=\left\{q\overline{m} \; :q\in W_\mathbb {H}(\Phi_{A_{m}})\right\}.$ As a consequence, if $q=q_{0}+q_{1}m+q_{2}n+q_{3}mn \in W_\mathbb {H}(A_{m})$ then  
    \begin{equation*}
         \big\{p \in \mathbb{H} : \; p_{1}=q_{1}\; \& \; p_{0}^{2}+p_{2}^{2}+p_{3}^{2}= q_{0}^{2}+q_{2}^{2}+q_{3}^{2}\big\} \subseteq  W_{\mathbb {H}}(A_{m}),
        \end{equation*}
         where $p=p_{0}+p_{1}m+p_{2}n+p_{3}mn.$
        \item [$(2)$] $W_{\mathbb{H}}(A_{m})$ is star-shaped and the star center relation is given by
     \begin{equation}\label{star centre}
  \mathcal{C}( W_{\mathbb {H}}(A_{m})) = \mathcal{C}( W_{\mathbb {H}}(\Phi_{A_{m}}))\overline{m}.  
     \end{equation} 
    \end{enumerate}  
\end{lemma}
\begin{proof}
\noindent Proof of $(1):$ Let $x \in \mathcal{H}$.  Then 
 \begin{align*}
     \langle x,A_{m}(x) \rangle = \langle x,A_{m}(x)m \rangle \overline{m} = \langle x,A_{m}(xm) \rangle \overline{m} =  \langle x,A_{m}R_{m}(x) \rangle \overline{m} =  \langle x, \Phi_{A_{m}}(x) \rangle \overline{m}.
 \end{align*}
This implies that $W_\mathbb {H}(A_{m})=\big\{q\overline{m} : \; q\in W_\mathbb {H}(\Phi_{A_{m}})\big\}.$ Thus the map $q \mapsto q\overline{m}$ is a homeomorphism from $ W_\mathbb {H}(\Phi_{A_{m}})$ to $W_\mathbb {H}(A_{m}).$  Finally, the consequence follows from the fact that $W_{\mathbb{H}}(\Phi_{A_{m}})$ is closed under the equivalence class.  \\

\noindent Proof of $(2):$ Following \cite[Theorem 3.5]{CDM}, the numerical range $W_{\mathbb {H}}(\Phi_{A_{m}})$ is star-shaped. This means there exists some  $q\in \mathcal{C}( W_{\mathbb {H}}(\Phi_{A_{m}})).$ We claim that $q\overline{m} \in \mathcal{C}(W_{\mathbb {H}}(A_{m})).$ Let $p \in W_{\mathbb {H}}(A_{m})$ and $t \in [0,1].$ Then by part $(1), \; pm \in W_{\mathbb {H}}(\Phi_{A_{m}})$ and so, $tpm+(1-t)q \in W_{\mathbb {H}}(\Phi_{A_{m}}).$ It follows that
$$tp+(1-t)q\overline{m} = [tpm+(1-t)q]\overline{m} \in W_{\mathbb {H}}(A_{m}).$$
Thus $W_{\mathbb {H}}(A_{m})$ is star-shaped. Further, we deduce that 
\begin{align*}
    q \in \mathcal{C}(W_{\mathbb {H}}(A_{m})) &\iff tp+(1-t)q \in  W_{\mathbb {H}}(A_{m}),  \text{ for every } p \in W_{\mathbb {H}}(A_{m}) \text{ and } t \in [0,1]\\
    &\iff tpm+(1-t)qm \in  W_{\mathbb {H}}(\Phi_{A_{m}}),  \text{ for every } p \in W_{\mathbb {H}}(A_{m}) \text{ and } t \in [0,1]\\
    &\iff qm \in \mathcal{C}(W_{\mathbb {H}}(\Phi_{A_{m}}))\\
    &\iff q \in \mathcal{C}(W_{\mathbb {H}}(\Phi_{A_{m}})) \overline{m}.
\end{align*}
Hence the result.
\end{proof}

The following proposition describe the geometric behaviour of the numerical range $W_{\mathbb {H}}(A_{m})$ in the right half of the $\mathbb{C}_{m}$-plane $H_{m}^{+} = \left\{\alpha +m  \beta : \; \alpha \geq 0,\beta \in \mathbb{R}\right\}.$ 

\begin{proposition}\label{intersection with real line}
Let  $A_{m} \in \mathcal{B}_{m}(\mathcal{H}).$ Then 
\begin{enumerate}
    \item [$(1)$] $W_{\mathbb {H}}(A_{m}) \cap \{\alpha m :\; \alpha \in \mathbb {R}\}$ is a nonempty connected subset of $\mathcal{C}( W_{\mathbb {H}}(A_{m})).$\\
    
    \item [$(2)$] If $L$ is a line parallel to real line in $\mathbb{C}_{m}$-plane, then $W_\mathbb {H}(A_{m}) \cap H_{m}^{+} \cap L$ is either empty or a connected set.  In particular, $W_\mathbb {H}(A_{m}) \cap \mathbb {R}^{+}$ is either empty or a connected set, where $\mathbb{R}^{+}=\{r \in \mathbb{R} : \; r \geq 0\}.$
\end{enumerate}
\end{proposition}
\begin{proof}
\noindent {Proof of $(1) :$} First, we prove the following fact    
    \begin{equation}\label{intersection with m-axis}
        W_{\mathbb {H}}(A_{m}) \cap \{\alpha m : \; \alpha \in \mathbb {R}\}= (W_{\mathbb {H}}(\Phi_{A_{m}}) \cap \mathbb {R})\overline{m}.
    \end{equation}
Suppose $ p \in W_\mathbb {H}(A_{m}) \cap \{\alpha m :\alpha \in \mathbb {R}\},$ then by Lemma \ref{numerical range of A_{m}}, $p = rm = q\overline{m}$ for some $r \in \mathbb{R}$ and for $q \in W_\mathbb {H}(\Phi_{A_{m}}).$ This means  $q=-r \in W_{\mathbb {H}}(\Phi_{A_{m}}) \cap \mathbb {R}$ and so, $p = q\overline{m} \in (W_{\mathbb {H}}(\Phi_{A_{m}}) \cap \mathbb {R})\overline{m}.$ The reverse inclusion follows from $(1)$ of Lemma \ref{numerical range of A_{m}}.

Now, using the fact that $\Phi_{A_{m}}$ is a quaternionic linear operator, it follows from  Corollary 3.3 and Theorem 3.5 of \cite{CDM} (also see \cite[Corollary 2.10]{Santhosh}) that $W_\mathbb {H}(\Phi_{A_{m}}) \cap \mathbb {R}$ is a nonempty connected subset of $\mathcal{C}( W_{\mathbb {H}}(\Phi_{A_{m}}))$. So, $\left(W_\mathbb {H}(\Phi_{A_{m}}) \cap \mathbb {R}\right)\overline{m}$ is a nonempty connected subset of $\mathcal{C}( W_{\mathbb {H}}(\Phi_{A_{m}}))\overline{m}.$ Therefore, the result follows from Equations \eqref{star centre},\eqref{intersection with m-axis}.\\

\noindent {Proof of $(2) :$} Since $L$ is a line parallel to real line in $\mathbb{C}_{m}$-plane, then $Lm:=\{qm : \; q\in L\}$ is a line parallel to $m$-axis in $\mathbb{C}_{m}$-plane. It follows from \cite[Lemma 2.11]{Santhosh} that $W_\mathbb {H}(\Phi_{A_{m}}) \cap \mathbb {C}_{m}^{+} \cap Lm$ is either empty or a connected set. Finally, by $(1)$ of Lemma \ref{numerical range of A_{m}} we see that  
\begin{equation*}
    W_\mathbb {H}(A_{m}) \cap H_{m}^{+} \cap L = (W_\mathbb {H}(\Phi_{A_{m}}) \cap \mathbb {C}_{m}^{+} \cap Lm)\overline{m}
\end{equation*}
is either empty or a connected set. In particular, $W_\mathbb {H}(A_{m}) \cap H_{m}^{+} \cap \mathbb{R}= W_\mathbb {H}(A_{m}) \cap \mathbb {R}^{+}$ is either empty or a connected set.
\end{proof}
Though the numerical range $W_\mathbb {H}(A_{m})$ is not necesaarily convex (see Example \ref{non convexity}), the Proposition \ref{intersection with real line} gives a geometric interpretation for the convexity of $W_\mathbb {H}(A_{m}) \cap H_{m}^{+}.$ The formal proof is given below.
\begin{theorem}\label{intersection of A_{m} with right half C_{m} plane}
 Let $A_{m} \in B_{m}(\mathcal{H}).$ Then $W_\mathbb {H}(A_{m}) \cap H_{m}^{+}$ is convex.
\end{theorem}
\begin{proof} Since $\Phi_{A_{m}}$ is a quaternionic linear operator, we know from \cite[Theorem 2.15]{Santhosh} that $W_\mathbb {H}(\Phi_{A_{m}}) \cap \mathbb {C}_{m}^{+}$ is always convex, and so $(W_\mathbb {H}(\Phi_{A_{m}}) \cap \mathbb {C}_{m}^{+})\overline{m}$. Therefore, $W_\mathbb {H}(A_{m}) \cap H_{m}^{+}$ is convex by Lemma \ref{numerical range of A_{m}}. Further, we can write 
\begin{equation*}
    W_\mathbb {H}(A_{m}) = \big\{[qm]\overline{m} : \; q \in W_\mathbb {H}(A_{m}) \cap H_{m}^{+} \big \},
\end{equation*}
which means that the numerical range $W_\mathbb {H}(A_{m})$ is represented by the convex region $W_\mathbb {H}(A_{m}) \cap H_{m}^{+}.$
\end{proof}
Now we turn our attention to the study of intersection of numerical range $W_{\mathbb{H}}(A_{m})$ with the planes orthogonal to $\mathbb{C}_{m}.$ We know from $(1)$ of Proposition \ref{intersection with real line} that $W_{\mathbb{H}}(A_{m})$ intersects the plane $\mathbb{C}_{m}$, however, it may not intersect $\mathbb{C}_{v}$-plane for $v \in \mathbb{S}\setminus\{\pm m\}$ (see Example \ref{need not to intersect opposite planes}). 

\begin{example} \label{need not to intersect opposite planes}
Consider the  map $A_{i} \colon \mathbb {H}^{2} \to \mathbb {H}^{2}$ given by 
  $$A_{i} (p,q) = (pi ,  2qi),\; \text{ for every } p,q \in \mathbb{H}.$$  Then $A_{i}$ is an $i$-semilinear operator. Let $p,q \in \mathbb{H}$ be such that $|p|^{2}+|q|^{2}=1.$ Then
   \begin{align*}
     \left \langle ( p ,  q) ,\; A_{i} ( p, q) \right \rangle & = \left \langle (p, q),\; ( pi, 2qi) \right \rangle 
    =\overline{p}pi+2\overline{q}qi
    =(\overline{p}p+2\overline{q}q)i
    =(1+|q|^{2})i.
   \end{align*}
   As $|q|^{2}$ can vary from $0$ to $1,$ we get $W_{\mathbb {H}}(A_{i}) = \{ ri : \; 1 \leq r \leq 2\}.$ It follows that $W_{\mathbb {H}}(A_{i}) \cap \mathbb{C}_{v} = \emptyset,$ for any $v \in \mathbb{S}\setminus \{ \pm i\}.$
\end{example}
In particular, by following Example \ref{need not to intersect opposite planes}, we see that $W_{\mathbb {H}}(A_{m}) \cap \mathbb{C}_{n}$ may be empty for $n \in \mathbb{S}$ such that $nm=-mn$. In the case when $W_{\mathbb {H}}(A_{m}) \cap \mathbb{C}_{n} \neq \emptyset$ then it is a circular region (i.e., for every $p \in W_{\mathbb {H}}(A_{m}) \cap \mathbb{C}_{n},$ it contains the circle of radius $|p|$ centered at origin). In fact, for every $v \in \mathbb{S}$ satisfying $mv=-vm$, we have  $W_{\mathbb {H}}(A_{m}) \cap \mathbb{C}_{v} \neq \emptyset$ and it is a circular region. We prove the next theorem.
\begin{theorem}\label{inclusion of circles in opposite plane}
 Let $A_{m} \in B_{m}(\mathcal{H})$ and let $n \in \mathbb{S}$ such that $nm=-mn$ and $W_{\mathbb {H}}(A_{m}) \cap \mathbb {C}_{n} \neq \emptyset .$ Then 
 \begin{enumerate}
     \item [$(1)$] for every $q \in W_\mathbb {H}(A_{m}) \cap \mathbb{C}_{n}, \; \alpha \in \mathbb{R}$ and $v \in \mathbb{S}$ with $vm= -mv,$ we have 
 \begin{equation*}
     |q|e^{\alpha v} \in W_\mathbb {H}(A_{m}).
 \end{equation*}
 This means $W_\mathbb {H}(A_{m}) \cap \mathbb{C}_{v}$ contains circle of radius $|q|$ centered at origin, for every $v \in \mathbb{S}$ with $vm= -mv.$ \\
 
     \item [$(2)$] the following inclusion hold true: $$\left\{q \in \mathbb {C}_{n} : \; \textbf{a} < |q| < \textbf{b} \right\} \subseteq W_{\mathbb {H}}(A_{m}) \cap \mathbb {C}_{n} \subseteq \left\{q \in \mathbb {C}_{n} : \; \textbf{a} \leq |q| \leq \textbf{b} \right\},$$ 
     where  $\textbf{a} := inf\big \{p : \; p \in  W_\mathbb {H}(A_{m}) \cap \mathbb{R}^{+} \big \} \; \text{and} \; \textbf{b} := sup\big \{p : \; p \in  W_\mathbb {H}(A_{m}) \cap \mathbb{R}^{+} \big \}.$
 \end{enumerate}
 Furthermore, inner circle of radius $\textbf{a}$ (outer circle of radius $\textbf{b}$) is in $W_{\mathbb {H}}(A_{m}) \cap \mathbb {C}_{n}$ if and only if infimum (supremum) attained. 
\end{theorem}
\begin{proof}
    \noindent {Proof of $(1) :$} Suppose $q \in W_\mathbb {H}(A_{m}) \cap \mathbb{C}_{n},$ then $q=|q|e^{n\theta}$ for some $\theta \in \mathbb{R}.$ Also, there is a unit vector $x \in \mathcal{H}$ satisfying, $q=|q|e^{n\theta}= \langle x,A_{m}(x) \rangle.$ Let $\alpha \in \mathbb{R}$ and $ v \in \mathbb{S}$ be such that $vm= -mv.$ Then by taking $y=xe^{\frac{n\theta}{2}}e^{\frac{-v\alpha}{2}}$, we see that $\|y\|=1$ and 
\begin{align*}
    \langle y,A_{m}(y)\rangle = \left \langle xe^{\frac{n\theta}{2}}e^{\frac{-v\alpha}{2}},A_{m}(xe^{\frac{n\theta}{2}}e^{\frac{-v\alpha}{2}}) \right\rangle &= \left \langle xe^{\frac{n\theta}{2}}e^{\frac{-v\alpha}{2}},A_{m}(x)me^{\frac{n\theta}{2}}e^{\frac{-v\alpha}{2}}\overline{m} \right \rangle \\
     &= e^{\frac{v\alpha}{2}} e^{\frac{-n\theta}{2}} \langle x,A_{m}(x) \rangle e^{\frac{-n\theta}{2}}e^{\frac{v\alpha}{2}}\\
     &= e^{\frac{v\alpha}{2}} e^{\frac{-n\theta}{2}} (|q|e^{n\theta}) e^{\frac{-n\theta}{2}}e^{\frac{v\alpha}{2}}\\
     &= |q|e^{v\alpha}.
\end{align*}    
As a result $|q|e^{v\alpha} \in W_{\mathbb {H}}(A_{m}),$ for every $\alpha \in \mathbb {R}$  and  $v \in \mathbb{S}$ satisfying, $vm= -mv.$ \\

\noindent {Proof of $(2) :$} Suppose $q = |q|e^{n\theta} \in \mathbb {C}_{n}$ with $\textbf{a} < |q| < \textbf{b}$ and $\theta \in\mathbb{R}$, then by using the fact that $ W_{\mathbb {H}}(A_{m}) \cap \mathbb {R}^{+}$ is connected (see Proposition \ref{intersection with real line}) and $\textbf{a}, \textbf{b}$ are infimum and supremum of the set respectively, we see that $ |q| \in W_{\mathbb {H}}(A_{m}) \cap \mathbb {R}^{+}.$ From Part $(1)$ , it follows that $q = |q|e^{n\theta}\in W_\mathbb {H}(A_{m}).$ It follows that  
\begin{equation*}
\{q \in \mathbb {C}_{n} : \textbf{a} < |q| < \textbf{b} \} \subseteq W_{\mathbb {H}}(A_{m}) \cap \mathbb {C}_{n}.  
\end{equation*}
On the other hand, if $q \in W_{\mathbb {H}}(A_{m}) \cap \mathbb {C}_{n},$ then  by taking $\alpha = 0$ in Part $(1)$, we get that $|q| \in W_{\mathbb {H}}(A_{m}) \cap \mathbb {R}^{+}$ and so $\textbf{a} \leq |q| \leq \textbf{b}.$ This means that 
\begin{equation*}
  W_{\mathbb {H}}(A_{m}) \cap \mathbb {C}_{n} \subseteq \{q \in \mathbb {C}_{n} : \; \textbf{a} \leq |q| \leq \textbf{b} \}.
\end{equation*}
   
\noindent Furthermore, the inner circle of radius ${\bf a}$ is in the intersection  $W_{\mathbb {H}}(A_{m}) \cap \mathbb {C}_{n}$ if and only if the infimum {\bf a} is in $W_{\mathbb {H}}(A_{m}) \cap \mathbb {R}^{+}.$ This can be seen as follows: if $\textbf{a}e^{\alpha n} \in W_{\mathbb {H}}(A_{m}) \cap \mathbb {C}_{n},$ for every $\alpha \in \mathbb{R}$ then the infimum {\bf a} is in $W_{\mathbb {H}}(A_{m}) \cap \mathbb {R}^{+}$ .  Conversely, if $\textbf{a} \in W_{\mathbb {H}}(A_{m}) \cap \mathbb {R}^{+}$ then from  Part $(1)$ we have $\textbf{a}e^{\alpha n} \in W_\mathbb {H}(A_{m})  \cap \mathbb {C}_{n},$ for every $\alpha \in \mathbb{R}.$ Similar argument will yield $\textbf{b} \in  W_{\mathbb {H}}(A_{m}) \cap \mathbb {R}^{+}$ if and only if $\textbf{b}e^{n\alpha} \in W_{\mathbb {H}}(A_{m}) \cap \mathbb {C}_{n}$ for every $\alpha \in \mathbb{R}.$ 
\end{proof}
\begin{remark}
For $A_{m} \in B_{m}(\mathcal{H})$ and $n\in \mathbb{S}$ with $nm=-mn,$ it is evident from Theorem \ref{inclusion of circles in opposite plane} that $W_{\mathbb {H}}(A_{m}) \cap \mathbb {C}_{n}$ is an annulus region (whenever it is nonempty). The structure of $W_{\mathbb {H}}(A_{m}) \cap \mathbb {C}_{n}$ depends on $\textbf{a,b}$ as follows:
\begin{enumerate}
    \item [$(1)$] If $\textbf{a}=\textbf{b}$, then $W_{\mathbb {H}}(A_{m}) \cap \mathbb {C}_{n}$ is a circle of radius $\textbf{a}$ centered at origin. For instance, from Equation \eqref{eq numerical range} of Example \ref{non convexity}, we see that $W_{\mathbb{H}}(A_{i})\cap \mathbb{R^{+}} = \{1\}$ with ${\bf a} = {\bf b} = 1.$ Moreover, $W_{\mathbb{H}}(A_{i}) \cap \mathbb{C}_{j}$ is a unit circle.
    \item [$(2)$] If $0 = \textbf{a}< \textbf{b},$ then $W_{\mathbb {H}}(A_{m}) \cap \mathbb {C}_{n}$ is a disk of radius $\textbf{b}$ centred at origin and so it is convex (see Example \ref{end points not attained}).  
    \item [$(3)$] If $0<\textbf{a}<\textbf{b},$ then $W_{\mathbb {H}}(A_{m}) \cap \mathbb {C}_{n}$ is an annulus region (described in Part $(2)$ of Theorem \ref{inclusion of circles in opposite plane}) and so it is not convex (see Example \ref{annulus region}).
    \item [$(4)$] The inner and outer circles need not to be contained in $W_{\mathbb {H}}(A_{m}) \cap \mathbb {C}_{n}$ (for instance, see Example \ref{end points not attained}). However, if $\mathcal{H}$ is finite dimensional then $W_{\mathbb {H}}(\Phi_{A_{m}})$ is compact by \cite[Theorem 2.6]{Santhosh} and hence $W_{\mathbb {H}}(A_{m})$ is compact  by Lemma \ref{numerical range of A_{m}}. As a result, the inner and outer circles are contained in $W_{\mathbb {H}}(A_{m}) \cap \mathbb {C}_{n},$ when $\mathcal{H}$ is finite dimensional.
\end{enumerate}
\end{remark} 
Next, we give an example of $j$-semilinear operator for which $\textbf{a}$ attains but not $\textbf{b}.$
\begin{example}\label{end points not attained}
  Define $A_{j} \colon \ell^{2}(\mathbb{N},\mathbb{H}) \to \ell^{2}(\mathbb{N},\mathbb{H})$ by 
\begin{equation*}
    A_{j}(q_{1},q_{2},q_{3},\cdots) = (-q_{2}j,-q_{3}j,-q_{4}j,\cdots),
\end{equation*}
for every $q_{\ell} \in \mathbb{H}, \; 1 \leq \ell < \infty.$ Then $A_{j}$ is a $j$-semilinear operator and the corresponding quaternionic linear operator $\Phi_{A_{j}}$ is given by
\begin{equation*}
    \Phi_{A_{j}}(q_{1},q_{2},q_{3},\cdots) = (q_{2},q_{3},q_{4},\cdots),
\end{equation*}
for every $q_{\ell} \in \mathbb{H}, \; 1 \leq r < \infty.$ Since $W_{\mathbb {H}}(\Phi_{A_{j}}) = \{q \in \mathbb{H} : \; |q| < 1 \}$ (see \cite[Example 3.3]{MBB}) then  by  Lemma \ref{numerical range of A_{m}} we conclude that
$$W_{\mathbb {H}}(A_{j}) = \{q \in \mathbb{H} : \; |q| < 1 \},$$ 
which is a convex set. Note that $\textbf{a}=0 \in W_{\mathbb {H}}(A_{j}) \cap \mathbb{R}^{+}$ but $\textbf{b}=1 \notin W_{\mathbb {H}}(A_{j})\cap \mathbb{R}^{+}.$
\end{example}
Now we give an example of an $i$-semilinear operator for which both $\textbf{a}$ and $\textbf{b}$ attain.
\begin{example}\label{annulus region}
     Let us define  $A_{i} \colon \mathbb{H}^{3} \to \mathbb{H}^{3}$  by 
    $$ A_{i}(q_{1},q_{2},q_{3}) = \left(q_{1}i-2jq_{1}i,\; -q_{2}i,\; -4q_{3}i+3kq_{3}i\right),$$
for every $q_{1},q_{2},q_{3} \in \mathbb{H}.$ Then $A_{i}$ is an $i$-semilinear operator and 
$$\Phi_{A_{i}}=A_{i}R_{i}=\begin{bmatrix} -1+2j & 0 & 0 \\ 0 & 1 & 0 \\ 0 & 0 & 4-3k
\end{bmatrix}_{3 \times 3}.$$
Since $\Phi_{A_{i}}$ is a quaternion diagonal matrix with diagonal entries $-1+2j, \; 1$, $4-3k,$ it follows from Lemma $2.1$ and Theorem 9.4 of  \cite{Zhang 1997} that  $-1+2i,\; 1,\; 4+3i$ are standard eigenvalues and hence 
\begin{equation}\label{convex hull}
 W_{\mathbb {H}}(\Phi_{A_{i}}) \cap \mathbb {C}^{+} = conv \{-1+2i,\; 1,\; 4+3i\},   
\end{equation}
the convex hull of $-1+2i, \; 1$ and $4+3i.$ By Lemma \ref{numerical range of A_{m}} we get
\begin{align*}
    W_{\mathbb {H}}(A_{i}) \cap H_{i}^{+} = conv \left\{-1+2i,\; 1,\; 4+3i\right\} \cdot \overline{i} = \left\{ 2\alpha + 3\gamma + \left( \alpha - \beta - 4\gamma \right)i : \; \alpha, \beta, \gamma \geq 0, \; \alpha + \beta + \gamma = 1 \right\}.
\end{align*}
Suppose $\alpha - \beta - 4\gamma = 0,$ then by using the fact that $\alpha + \beta + \gamma = 1$ we obtain 
\begin{equation}\label{calculation for real line}
    2\alpha - 3\gamma =1, \; \text{where}\; \alpha + \gamma \leq 1.
\end{equation}
From Equation \eqref{calculation for real line} we can write that $\gamma = \frac{(2\alpha - 1)}{3} \geq 0$ and so, $\alpha \geq \frac{1}{2}.$ On the other hand, by using the condition $\alpha + \gamma \leq 1,$ we deduce that $\alpha \leq \frac{4}{5}.$ This implies that
\begin{equation*}
    2\alpha + 3\gamma = 4 \alpha - 1, \; \text{ where } \frac{1}{2} \leq \alpha \leq \frac{4}{5}.
\end{equation*}
As a result, $W_{\mathbb {H}}(A_{i}) \cap \mathbb{R}^{+} = \left[1,\frac{11}{5} \right].$ So, from  Theorem \ref{inclusion of circles in opposite plane} we have
$$W_{\mathbb {H}}(A_{i}) \cap \mathbb{C}_{j} = \Big\{re^{j\theta} : 
\; 1 \leq r \leq \frac{11}{5} \; \text{ and } \; \theta \in \mathbb{R} \Big\}.$$
Moreover, by using Lemma \ref{numerical range of A_{m}} and Equation \eqref{convex hull}, we conclude that 
$$ q \in  W_{\mathbb {H}}(A_{i}) \; \text{ if and only if } q = (2\alpha-3\gamma-1)i+q_{1}+q_{2}j+q_{3}k, $$ 
for $ \alpha, \gamma \geq 0$ such that $(\alpha + \gamma) \leq 1\;\; \text{and}\;\; q_{1}^{2}+q_{2}^{2}+q_{3}^{2}=2\alpha + 3 \gamma. $
\end{example}
The numerical range of $i$-semilinear operator $A_{i}$ defined in Example \ref{annulus region} is drawn below. The intersection of $W_{\mathbb {H}}(A_{i})$ in the $3$-dimensional space spanned by $1,i,j$ is not convex (see Figure \ref{intersection with 1,i,j}). Whereas, its intersection with the $\mathbb{C}_{j}$-plane is annulus region where both $\textbf{a}$ and $\textbf{b}$ attains (see Figure \ref{C_{j}}). Finally, its intersection with $H_{i}^{+}$ is a convex region as plotted in Figure \ref{H_{+}}.   
\begin{figure}[H]
    \centering
        \centering
        \includegraphics[height =5cm, width=0.5\linewidth]{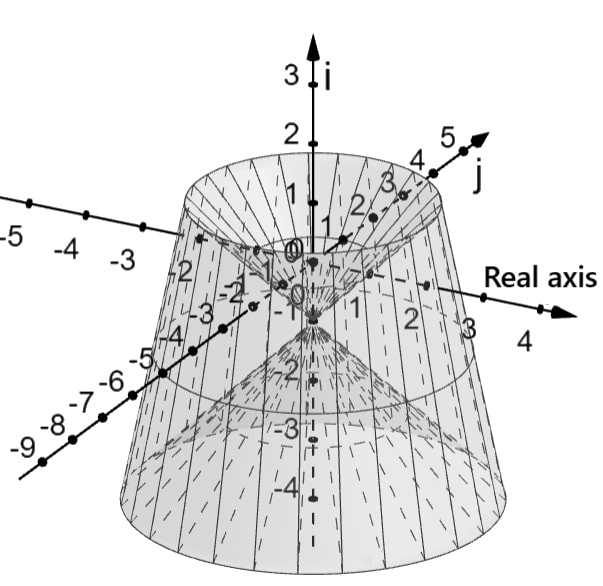}
        \caption{$W_{\mathbb {H}}(A_{i}) \cap span_{\mathbb{R}}\{1,i,j\}.$}
         \label{intersection with 1,i,j}
\end{figure}
\begin{figure}[H]
    \centering
    \begin{minipage}{0.48\textwidth} 
        \centering
        \includegraphics[height =4.5cm, width=\linewidth]{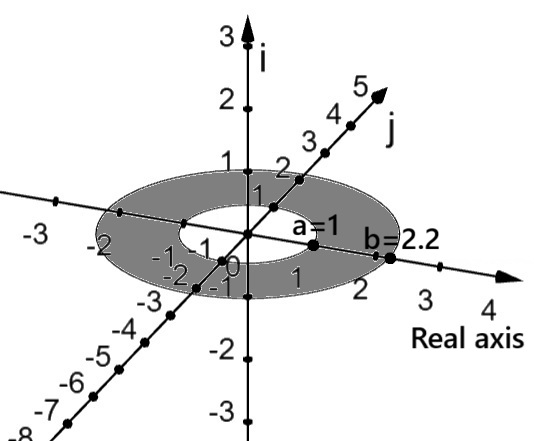}
        \caption{$W_{\mathbb {H}}(A_{i}) \cap \mathbb{C}_{j}.$}
        \label{C_{j}}
    \end{minipage} 
    \begin{minipage}{0.48\textwidth} 
        \centering
        \includegraphics[height =4.5cm, width=\linewidth]{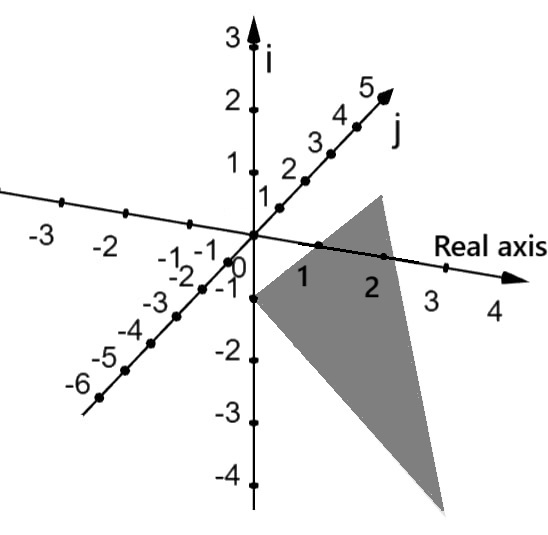}
        \caption{$W_{\mathbb {H}}(A_{i}) \cap  H_{i}^{+}.$}
        \label{H_{+}}
    \end{minipage}
\end{figure}
In the following theorem we give necessary and sufficient conditions for the convexity of the numerical range of $m$-semilinear operators.
\begin{theorem}\label{convexity conditions}
    Let $A_{m} \in \mathcal{B}_{m}(\mathcal{H}).$ Then the following are equivalent:
    \begin{enumerate}
        \item [$(1)$] $W_{\mathbb{H}}(A_{m})$ is convex.
        \item [$(2)$] $W_{\mathbb{H}}(A_{m}) \cap \mathbb{C}_{m}$ is convex.
        \item [$(3)$] $W_{\mathbb{H}}(A_{m} : \mathbb{C}_{m}) = W_{\mathbb{H}}(A_{m}) \cap \mathbb{C}_{m}.$
        \item [$(4)$] $W_{\mathbb{H}}(A_{m} : Y) = W_{\mathbb{H}}(A_{m}) \cap Y, \;$ where $Y=\{\alpha m :\; \alpha \in \mathbb {R}\}.$
    \end{enumerate} 
\end{theorem}
\begin{proof}

Recall from Lemma \ref{numerical range of A_{m}} that 
\begin{equation}\label{eq: numerical range of A_{m}}
    W_{\mathbb{H}}(A_{m}) = W_{\mathbb{H}}(\Phi_{A_{m}}) \overline{m} = \left\{q\overline{m} : \; q \in W_{\mathbb{H}}(\Phi_{A_{m}})\right\}.
\end{equation}  Firstly, we assume that  $W_{\mathbb{H}}(A_{m})$ is convex and prove the rest of the equivalent conditions. Here $\Phi_{A_{m}}$ is a quaternionic linear operator on $\mathcal{H}$ and from the assumption we see that $W_{\mathbb{H}}(\Phi_{A_{m}})$ is convex. So, from Theorem 2 and Theorem 3 of  \cite{Yeung 1984} and \cite[Theorem 3.1]{CDM} it follows that
\begin{enumerate}
    \item[(a)] $W_{\mathbb{H}}(\Phi_{A_{m}} : \mathbb{C}_{m}) = W_{\mathbb{H}}(\Phi_{A_{m}}) \cap \mathbb{C}_{m}$ 
    \item[(b)] $W_{\mathbb{H}}(\Phi_{A_{m}} : \mathbb{R}) = W_{\mathbb{H}}(\Phi_{A_{m}}) \cap \mathbb{R}$
    \item[(c)] $ W_{\mathbb{H}}(\Phi_{A_{m}}) \cap \mathbb{C}_{m}$ is convex.
\end{enumerate}
Applying $(c)$, we deduce that
\begin{equation}\label{equivalent condition}
    W_{\mathbb{H}}(A_{m}) \cap \mathbb{C}_{m} = W_{\mathbb{H}}(\Phi_{A_{m}}) \overline{m} \cap \mathbb{C}_{m} = \left(W_{\mathbb{H}}(\Phi_{A_{m}}) \cap \mathbb{C}_{m}\right)\overline{m}
\end{equation}
is convex. This proves $(1)$ implies $(2).$ Now by applying $(a)$ we deduce that
\begin{align*}
    W_{\mathbb{H}}({A_{m}}) \cap \mathbb{C}_{m} = \left(W_{\mathbb{H}}(\Phi_{A_{m}}) \cap \mathbb{C}_{m}\right)\overline{m} &= W_{\mathbb{H}}(\Phi_{A_{m}} : \mathbb{C}_{m})\overline{m}\\
    &= \left\{\left(\frac{1}{2}\left (q+\overline{q}\right ) - \frac{1}{2}\left (qm+\overline{qm}\right )m\right)\overline{m} : \; q \in W_{\mathbb{H}}(\Phi_{A_{m}}) \right\}\\
   &= \left\{ \frac{1}{2}\left (q+\overline{q}\right )\overline{m} - \frac{1}{2}\left (qm+\overline{qm}\right ) : \; q \in W_{\mathbb{H}}(\Phi_{A_{m}}) \right\}\\
   &= \left\{ \frac{1}{2}\left (q\overline{m}m+\overline{q\overline{m}m}\right )\overline{m} + \frac{1}{2}\left (q\overline{m}+\overline{q\overline{m}}\right ) : \; q \in W_{\mathbb{H}}(\Phi_{A_{m}}) \right\}.
\end{align*}
If we take $q\overline{m}=p,$ we get
\begin{align*}
    W_{\mathbb{H}}({A_{m}}) \cap \mathbb{C}_{m} = \left\{\frac{1}{2}\left (p+\overline{p}\right ) - \frac{1}{2}\left (pm+\overline{pm}\right )m : \; p \in W_{\mathbb{H}}(A_{m}) \right\} = W_{\mathbb{H}}({A_{m}}:\mathbb{C}_{m}).
\end{align*}
This shows that $(1)$ implies $(3).$ Further, if $Y = \left\{ \alpha m:\; \alpha \in \mathbb{R} \right\}$ represents $m$-axis, then by applying $(b)$ we conclude that
\begin{align*}
   W_{\mathbb{H}}(A_{m}) \cap Y = (W_{\mathbb{H}}(\Phi_{A_{m}}) \cap \mathbb{R})\overline{m} = W_{\mathbb{H}}(\Phi_{A_{m}} : \mathbb{R})\overline{m} &= \left\{\left(\frac{1}{2}\left (q+\overline{q}\right ) \right)\overline{m} : \; q \in W_{\mathbb{H}}(\Phi_{A_{m}}) \right\}\\
   &= \left\{ \frac{1}{2}\left (q\overline{m}m+\overline{q\overline{m}m}\right )\overline{m} : \; q \in W_{\mathbb{H}}(\Phi_{A_{m}}) \right\}\\
   &= \left\{ - \frac{1}{2}\left (pm+\overline{pm}\right )m : \; p \in W_{\mathbb{H}}(A_{m}) \right\}\\
   &=W_{\mathbb{H}}({A_{m}}: Y).
\end{align*}
This means that $(1)$ implies $(4)$ is established. Now we prove that $(2),(3)$ and $(4)$ implies $(1).$ In view of Equation \eqref{eq: numerical range of A_{m}}, proving $(1)$ is equivalent to show that $W_{\mathbb{H}}(\Phi_{A_{m}})$ is convex.\\

\noindent Proof of $(2) \Rightarrow (1):$ If $W_{\mathbb{H}}(A_{m}) \cap \mathbb{C}_{m}$ is convex, then from Equation \eqref{equivalent condition} and \cite[Theorem 3.1]{CDM},  $W_{\mathbb{H}}(\Phi_{A_{m}})$ is convex.\\

\noindent Proof of $(3) \Rightarrow (1):$ Assume $W_{\mathbb{H}}(A_{m} : \mathbb{C}_{m}) = W_{\mathbb{H}}(A_{m}) \cap \mathbb{C}_{m},$ then $W_{\mathbb{H}}(\Phi_{A_{m}} : \mathbb{C}_{m}) = W_{\mathbb{H}}(\Phi_{A_{m}}) \cap \mathbb{C}_{m}$ and by \cite[Theorem 2]{Yeung 1984}, $W_{\mathbb{H}}(\Phi_{A_{m}})$ is convex.\\

\noindent Proof of $(4) \Rightarrow (1):$ Suppose $W_{\mathbb{H}}(A_{m} : Y) = W_{\mathbb{H}}(A_{m}) \cap Y,$ then $W_{\mathbb{H}}(\Phi_{A_{m}} : \mathbb{R}) = W_{\mathbb{H}}(\Phi_{A_{m}}) \cap \mathbb{R}.$ By applying \cite[Theorem 3]{Yeung 1984}, we conclude that $W_{\mathbb{H}}(\Phi_{A_{m}})$ is convex.
\end{proof}

The following theorem describes the structure of numerical range of $m$-conjugation operators. In particular, we show that the numerical range of $m$-conjugation is convex when the dimension of $\mathcal{H}$ is at least $2.$  
\begin{theorem}\label{numerical range of m-conjugation}
 Let $J_{m}$ be an $m$-conjugation on $\mathcal {H}.$ Then 
 \[ W_{\mathbb{H}}(J_{m}) = \left\{ \begin{array}{cc}
     \left\{\alpha + \beta n \; \colon n \in \mathbb {S}, \; nm=-mn, \; \alpha^{2} + \beta^{2}=1 \right\}, & {\text if}\; dim (\mathcal{H})=1; \\
      & \\
    \left\{\alpha + \beta n \; \colon n\in \mathbb {S}, \; nm=-mn, \; \alpha^{2} + \beta^{2} \leq 1 \right\}, & {\text if}\; dim (\mathcal{H}) \geq 2.  
 \end{array}\right.
 \]
\end{theorem}
\begin{proof}
 Since $J_{m}$ is an $m$-conjugation on $\mathcal{H},$ then from Theorem \ref{conjugation} there exists a Hilbert basis $\mathcal{N} = \{e_{\ell} \colon \ell \in \mathbb{N}\}$ of $\mathcal{H}$ such that    
    \begin{equation}\label{action of J_{m}}
        J_{m}(y) = \sum_{\ell \in \mathbb N} e_{\ell} m\langle e_{\ell}, y\rangle \overline{m},\; \text{ for every } y \in \mathcal{H}.
    \end{equation}
     Let $x \in \mathcal{H}$ be a unit vector. Then
    $$\langle x,J_{m}(x) \rangle=\langle x,\sum_{\ell \in \mathbb N} e_{\ell} m\langle e_{\ell}, x\rangle \overline{m}\rangle=\sum_{\ell \in \mathbb N} \langle x,e_{\ell} \rangle m \langle e_{\ell},x \rangle \overline{m}.$$ This implies that
    \begin{equation}\label{eq: anticommute with m}
     m\langle x,J_{m}(x) \rangle\overline {m}=m\left(\sum_{\ell \in \mathbb N} \langle x,e_{\ell} \rangle m \langle e_{\ell},x \rangle \overline {m} \right)\overline {m} = \sum_{\ell \in \mathbb N} m\langle x,e_{\ell} \rangle \overline {m}\langle e_{\ell},x \rangle = \overline{\langle x,J_{m}(x) \rangle}.   
    \end{equation}
    We know that $\langle x,J_{m}(x) \rangle= a + b v \in \mathbb{C}_{v},$ where 
    $$a = Re(\langle x,J_{m}(x) \rangle), \; b = |Im(\langle x,J_{m}(x) \rangle)|,  \text{ and } v = \frac{Im(\langle x,J_{m}(x) \rangle)}{|Im(\langle x,J_{m}(x) \rangle)|}. $$
    Substitute this in Equation \eqref{eq: anticommute with m}, we get $m( a + bv)\overline{m} =  a - bv.$ Equivalently, $mv=-vm.$ As $J_{m}$ is an isometry, we have by Cauchy–Schwarz inequality (see \cite[Proposition 2.2]{GMP}) that 
    \begin{equation}\label{inclusion in opposite planes}
        a^{2} +b^{2} = |\langle x,J_{m}(x) \rangle|^{2} \leq \|x\|^{2}\|J_{m}(x)\|^{2}=1.
    \end{equation} 
    Now we consider the following two cases.\\
    
\noindent{\textbf{Case 1 : dim $(\mathcal H) =1.$}}\\
Without loss of generality, we take $\mathcal{H}=\mathbb{H}.$ From Equation \eqref{action of J_{m}} there is a unit quaternion $u \in \mathbb{H}$ such that
$$J_{m}(y)=um\overline{u}y\overline{m}, \; \text{for every}\; y\in \mathbb{H}. $$
 So, for any $x \in \mathbb{H}$ with $\|x\|=1,$ we have 
\begin{equation}\label{modulus must be 1}
    |\langle x,J_{m}(x)\rangle| = |\langle x, um\overline{u}x\overline{m} \rangle| = |\overline{x}um\overline{u}x\overline{m}|=1.
\end{equation}
From Equation \eqref{eq: anticommute with m}, \eqref{modulus must be 1} ,$W_\mathbb {H}(J_{m}) \subseteq \{\alpha+\beta n \; \colon n \in \mathbb {S}, \; nm=-mn, \; \alpha^{2} + \beta^{2}=1\}.$ On the other hand, if $n\in \mathbb{S}$ such that $nm=-mn$ and $p \in \mathbb{C}_{n}$ with $|p|=1$ then $\langle u,J_{m}(u)\rangle = \langle u, um\overline{u}u\overline{m}\rangle = 1 \in W_\mathbb {H}(J_{m}).$
Applying $(1)$ of Theorem \ref{inclusion of circles in opposite plane} we see that $p \in W_\mathbb {H}(J_{m}).$
As a result we have
$$W_\mathbb {H}(J_{m}) = \{\alpha + \beta n \; \colon n \in \mathbb {S}, \; nm=-mn, \; \alpha^{2} + \beta^{2}=1\}.$$

\noindent{\textbf{Case $2$ : dim $(\mathcal {H}) \geq 2$.}} \\
Note that from Equations \eqref{eq: anticommute with m}, \eqref{inclusion in opposite planes}, $W_\mathbb {H}(J_{m}) \subseteq \{\alpha + \beta n \; \colon n\in \mathbb {S}, \; nm=-mn, \; \alpha^{2} + \beta^{2} \leq 1\}.$ Now, we establish the reverse inclusion. Firstly, we see that $1 = \langle e_{\ell}, J_{m}(e_{\ell}) \rangle \in W_\mathbb {H}(J_{m})$ for any vector $e_{\ell} \in \mathcal{N}$ (see Equation \eqref{action of J_{m}}). To show $0 \in W_\mathbb {H}(J_{m}),$ let us take two linearly independent unit vectors $ x_{1}, y_{1} \in \mathcal {H} $. Clearly,  $0 \in W_{\mathbb{H}}(J_{m})$ when either $ \langle x_{1},J_{m}(x_{1}) \rangle = 0$ or $\langle y_{1},J_{m}(y_{1}) \rangle = 0.$ Otherwise, in particular we can write
$$ \langle y_{1},J_{m}(y_{1})\rangle = ae^{v\theta} \; \text{for some}\; a>0, \theta \in \mathbb{R} \; \text{ and }\; v\in \mathbb{S}. $$  From Equation \eqref{eq: anticommute with m} we see that $vm=-mv.$ If we choose ${\bf y=y_{1}e^{\frac{v\theta}{2}}}$, we get that $\langle y,J_{m}(y) \rangle = a \in \mathbb {R}.$ Further, if  $\langle x_{1},J_{m}(y)\rangle = be^{u\phi}$ for some $b\in \mathbb{R}, \phi \in \mathbb{R}$ and $u \in \mathbb{S},$ then by taking ${\bf x = x_{1} e^{u\phi}}$, we see that  $x$ and $y$ are two linearly independent unit vectors satisfying, $\langle x, J_{m}(y) \rangle = b \in \mathbb{R}.$ Using the property of $J_{m},$ we deduce that 
$$\langle y,J_{m}(x)\rangle  = m\langle J_{m}(y),J_{m}^{2}(x) \rangle \overline {m} = m\langle J_{m}(y),x \rangle \overline {m} = m\overline{b} \; \overline{m} = b.$$ 
If $\langle x,J_{m}(x) \rangle = 0$ then we are done. Otherwise, from Equation \eqref{eq: anticommute with m} we have $ \langle x,J_{m}(x) \rangle = re^{n\psi}$ for some $r>0, \psi \in \mathbb{R} \; \text{ and } \; n \in \mathbb {S}$ where $nm=-mn.$ For each $ q \in \mathbb{C}_{n},$ assign  the unit vector
\begin{equation*}
  u(q) = \frac{x + yq}{\|x + yq\|}.  
\end{equation*}
 Then, following the similar calculation as in \cite[Proposition 2.1]{KM}, we see that $\langle u(q),J_{m}(u(q))\rangle$ is a quadratic polynomial in variable $q$ with coefficients in $\mathbb{C}_{n}.$ So, there exists $q_{0} \in \mathbb{C}_{n}$ such that $\left\langle u(q_{0}),J_{m}(u(q_{0})) \right\rangle = 0$ and hence $0 \in W_\mathbb {H}(J_{m}).$

Since $0,1 \in  W_\mathbb {H}(J_{m})$ and $W_\mathbb {H}(J_{m}) \cap \mathbb{R}^{+}$ is connected by $(2)$ of Theorem \ref{intersection with real line}, the interval $[0,1] \subset W_\mathbb {H}(J_{m}).$ Finally, applying $(1)$ of Theorem \ref{inclusion of circles in opposite plane}, we get
$$W_\mathbb {H}(J_{m})=\{\alpha + \beta n \; \colon n\in \mathbb {S}, \; nm=-mn, \; \alpha^{2} + \beta^{2} \leq 1 \}.$$
In summary, $W_\mathbb {H}(J_{m})$ is a $3$-dimensional unit sphere in $span_{\mathbb{R}}\{1,n,mn\}$ when $\mathcal{H}$ is $1$-dimensional Hilbert space. If the dimension of $\mathcal{H}$ is at least $2,$ then $0 \in W_\mathbb {H}(J_{m})$ and it is a $3$-dimensional closed unit ball in $span_{\mathbb{R}}\{1,n,mn\}$ (see Figure \ref{fig : nmerical range of m-conjugation 3D}). In Figure \ref{fig : nmerical range of m-conjugation 2D} we have drawn the numerical range $W_\mathbb {H}(J_{m})$ in the space $span_{\mathbb{R}}\{1,m,n\}.$
\end{proof}
\hspace{1cm} \includegraphics[width=6cm, height=5cm]{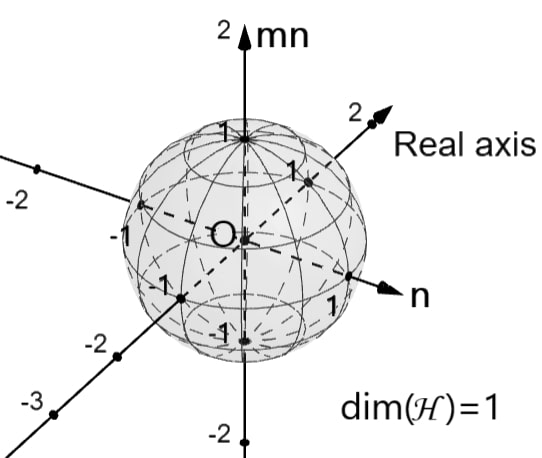}
\hspace{1cm} \includegraphics[width=6cm, height=5cm]{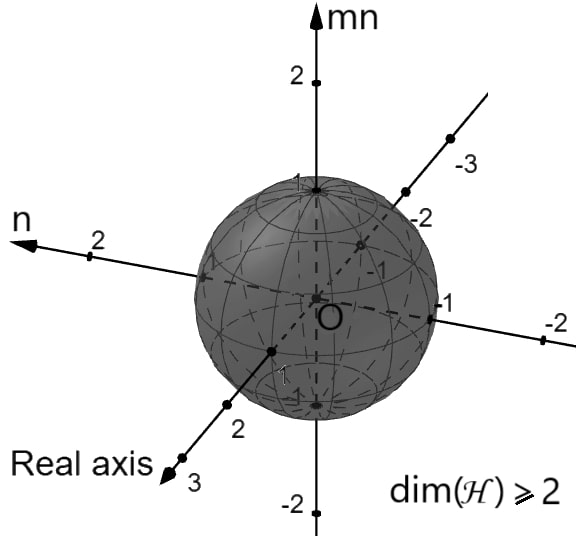}
\begin{center}
\captionof{figure}{$W_{\mathbb {H}}(J_{m}) \cap span_{\mathbb{R}}\{1,n,mn\}$}\label{fig : nmerical range of m-conjugation 3D}
\end{center}
\hspace{1.8cm} \includegraphics[width=6cm, height=5cm]{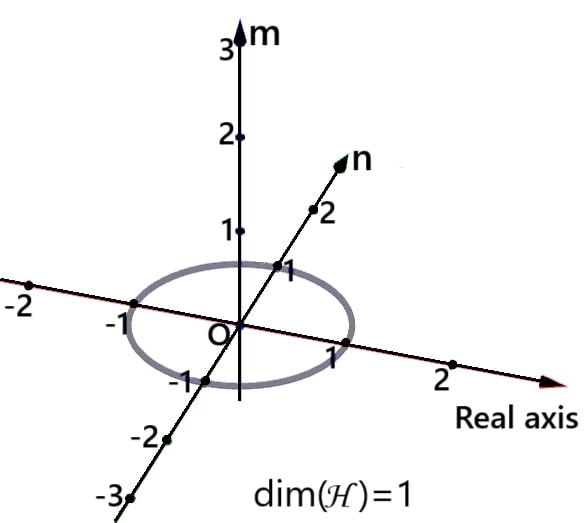}
\hspace{1.5cm} \includegraphics[width=6cm, height=5cm]{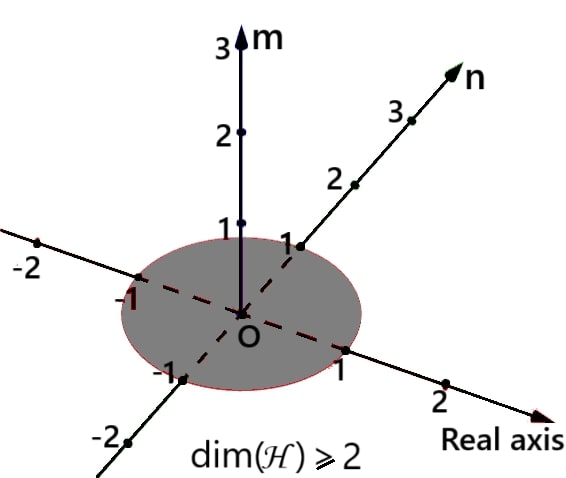}
\begin{center}
\captionof{figure}{$W_{\mathbb {H}}(J_{m}) \cap span_{\mathbb{R}}\{1,m,n\}$}\label{fig : nmerical range of m-conjugation 2D}
\end{center}
\begin{corollary}
    Let $m \in \mathbb{S}$ and $\{e_{\ell} \colon \ell \in \mathbb{N}\}$ of $\mathcal{H}$ be a Hilbert basis of $\mathcal{H}$. If $L_{m}$ is a left multiplication operator operator on $\mathcal{H},$ then 
    $$W_{\mathbb{H}}(L_{m}) = \left\{ \begin{array}{cc}
    \mathbb{S}, & {\text if}\; dim (\mathcal{H}) = 1; \\
     & \\
    \left\{rv \colon 0 \leq r \leq 1, v \in \mathbb{S} \right\}, & {\text if}\; dim (\mathcal{H}) \geq 2.  
 \end{array}\right.$$
\end{corollary}
\begin{proof}
    Suppose $J_{m} = L_{m}R_{\overline{m}},$ then it follows from Theorem \ref{conjugation} and Proposition \ref{right multiplication operator} that $J_{m}$ is an $m$-conjugation and $\Phi_{J_{m}} = L_{m}.$ From $(1)$ of Lemma \ref{numerical range of A_{m}}, we obtain
    \begin{equation}\label{eq: Lm}
        W_{\mathbb{H}}(L_{m}) = W_{\mathbb{H}}(\Phi_{J_{m}}) \overline{m} m = W_{\mathbb{H}}(J_{m})\; m = \{ qm \colon q \in W_{\mathbb {H}}(J_{m}) \}.
    \end{equation}
    Suppose that dim $\mathcal{H} = 1$, then $W_{\mathbb{H}}(J_{m})$ is a unit sphere in $span_{\mathbb{R}}\{1,n,nm\}$ (for $n \in \mathbb{S}$ such that $mn = -nm$) by Theorem \ref{numerical range of m-conjugation}, and it follows from Equation \eqref{eq: Lm} that $W_{\mathbb{H}}(L_{m})$ is a unit sphere in $span_{\mathbb{R}}\{1,n,nm\} m = span_{\mathbb{R}}\{m,n,mn\}$. Hence $W_{\mathbb{H}}(L_{m}) = \mathbb{S}.$  Now, consider the case dim $\mathcal{H} \geq 2$ then from Theorem \ref{numerical range of m-conjugation} and Equation \eqref{eq: Lm}, we see that $W_{\mathbb{H}}(L_{m})$ is unit ball in $span_{\mathbb{R}}\{m,n,mn\}.$ Therefore,  by similar argument, we have
    $$ W_{\mathbb{H}}(L_{m}) = \left\{rv \colon 0 \leq r \leq 1, v \in \mathbb{S} \right\}.$$
\end{proof}
\subsection*{Acknowledgment}
 The first named author would like to thank SERB (India) for a financial support in the form of a Startup Research Grant (File No. SRG/2022/001795). The authors acknowledge DST for their support to the Department of Mathematical Science, IISER Mohali  for a financial support in the form of the FIST grant (File No. SR/FST/MS-I/2019/46(C)). 

\subsection*{Data Availability Statement} There is no data associated with this manuscript.

\subsection*{Declaration}
The authors have no conflicts of interest to declare that are relevant to the content of this article.

\end{document}